\documentclass[11pt,reqno]{amsart}
\usepackage[T1]{fontenc}
\usepackage{lmodern,amssymb,amsmath,amsthm}
\usepackage[letterpaper,margin=1in]{geometry}
\usepackage[expansion=false]{microtype}
\usepackage[hidelinks]{hyperref}
\numberwithin{equation}{section}
\newtheorem{theorem}{Theorem}[section]
\newtheorem{lemma}[theorem]{Lemma}
\newtheorem{proposition}[theorem]{Proposition}
\newtheorem{corollary}[theorem]{Corollary}
\newcommand{\R}{\mathbb R}
\newcommand{\F}{\mathbb F}
\newcommand{\C}{\mathbb C}
\newcommand{\N}{\mathbb N}
\newcommand{\E}{\mathbb E}
\newcommand{\one}{\mathbf 1}
\newcommand{\B}{\mathcal B}
\newcommand{\K}{\mathcal K}
\newcommand{\V}{\mathcal V}
\newcommand{\PP}{\mathcal P}
\newcommand{\eps}{\varepsilon}
\newcommand{\ess}{\mathrm{ess}}
\newcommand{\wot}{\xrightarrow{\mathrm{WOT}}}
\DeclareMathOperator{\codim}{codim}
\DeclareMathOperator{\dist}{dist}
\DeclareMathOperator{\rank}{rank}
\DeclareMathOperator{\tr}{tr}
\DeclareMathOperator{\Iso}{Iso}
\newcommand{\RR}{\mathcal R}
\newcommand{\TT}{\mathsf T}
\newcommand{\U}{\mathcal U}
\DeclareMathOperator{\Lip}{Lip}
\title[Finite-Codimensional Geometry and Nonlinear Rigidity]{Finite-Codimensional Geometry and\\
Nonlinear Rigidity in Banach Spaces}
\author{Jian Wu}
\date{}
\makeatletter
\let\paper@setauthors\@setauthors
\renewcommand{\@setauthors}{%
  \paper@setauthors
  \nobreak
  \begingroup
    \centering\normalfont\small
    \textit{Corresponding author}\enspace Jian Wu\enspace
    \href{mailto:xingxingwu2022@163.com}{\texttt{xingxingwu2022@163.com}}\par
  \endgroup}
\makeatother
\makeatletter
\@ifundefined{subjclassname@2020}{\@namedef{subjclassname@2020}{\textup{2020} Mathematics Subject Classification}}{}
\makeatother
\hypersetup{pdfauthor={Jian Wu},pdftitle={Finite-Codimensional Geometry and Nonlinear Rigidity in Banach Spaces}}
\begin{document}
\begin{abstract}
We characterize Hilbert spaces among infinite-dimensional real or
complex Banach spaces \(X\) with asymptotically transitive norms by
the growth of the codimension required for approximate
Birkhoff--James orthogonality.

For \(e\in S_X\) and \(\delta>0\), let \(R_n(e,\delta)\) be the
maximum, over all \(n\)-dimensional subspaces \(V\) containing \(e\),
of the least codimension in \(V\) of a subspace \(Y\subset V\)
satisfying \(\|y\|\le(1+\delta)\|y+te\|\) for all \(y\in Y\)
and all scalars \(t\). In Hilbert spaces \(R_n(e,\delta)=1\).
Otherwise, for some \(\delta_X>0\), \(R_n(e,\delta_X)=n^{1-o(1)}\)
as \(n\to\infty\), uniformly in \(e\).

In the non-Hilbert case we prove the rigidity estimate
\(\Lip(J_Z+K)\ge 1+c_X\Lip(K)\)
for every closed finite-codimensional subspace \(Z\subset X\),
every nonempty relatively open convex set \(\Omega\subset Z\)
and every locally compact Lipschitz map \(K:\Omega\to X\).
Here \(J_Z:Z\hookrightarrow X\) is the inclusion and \(c_X>0\)
depends only on \(X\).

For \(X=L^p([0,1];E)\), \(1\le p<\infty\), with \(E\) any nonzero
Banach space, we impose no transitivity assumption. We determine
the minimum Lipschitz constant of such perturbations \(F=J_Z+K\)
with prescribed increment \(F(a)-F(b)\) at distinct points
\(a,b\in\Omega\). A minimizer is the
restriction of a linear operator \(A\) with \(\rank(A-I)\le1\).
When \(F(a)=F(b)\), the minimum gives the exact threshold between
codimension one and linear growth in the direction of \(a-b\).

We also give six equivalent characterizations of Hilbert spaces
among asymptotically transitive Banach spaces, yielding
reformulations of Mazur's rotation problem.

As applications, we answer Problems~5.4, 5.5 and~5.11 of
Cabello S\'anchez, Ferenczi and Randrianantoanina on isometries,
contractive projections and almost transitive renormings.
\end{abstract}

\maketitle
\vspace{-1.7\baselineskip}
\raggedbottom

\section{Introduction}\label{sec:intro}

Let \(P\) be a norm-one projection onto a proper subspace \(Y\) of
finite codimension in a Banach space \(X\). For any unit vector
\(e\in\ker P\),
\[
       P(y+te)=y,\qquad \|y\|\le\|y+te\|
                     \qquad(y\in Y,\ t\text{ a scalar}).
\]
The same projection is nonexpansive, and its displacement \(I-P\)
has finite rank. These two properties lead to two quantitative
questions. If we allow a small relative error in the inequality,
how many dimensions must we lose in choosing \(Y\) inside a
finite-dimensional section? If we replace \(P\) by a Lipschitz map
\(F\) with locally compact displacement, how much can \(I-F\) vary
when \(\Lip(F)\) is close to one?

We study both questions for asymptotically transitive norms.
They meet in a two-point problem on Bochner spaces. There, the
least Lipschitz constant of a map identifying two prescribed points
determines how the required codimension grows in their direction.
This last result holds without any transitivity assumption.

Throughout, \(X\) is an infinite-dimensional real or complex Banach
space unless otherwise specified. We write \(\F\) for the scalar
field, \(d_{\F}=[\F:\R]\), \(B_X\) for the closed unit ball and
\(S_X\) for the unit sphere. We take all subspaces of finite codimension
to be closed. Dimensions, codimensions and ranks are over \(\F\) unless
indicated otherwise. Set \(a_+=\max\{a,0\}\) for \(a\in\R\).
Write \(\B(X)\) for the bounded linear operators
on \(X\) and \(G=\Iso(X)\) for its surjective linear isometries.
The norm is \emph{transitive} if \(Ge=S_X\) for each \(e\in S_X\)
and \emph{almost transitive} if each such orbit is dense in \(S_X\).
Following Talponen~\cite{tal}, we call it \emph{asymptotically transitive}
if for every \(e,x\in S_X\) and \(\eta>0\) there is a linear
automorphism \(U\) of \(X\) with
\[
            Ue=x,\qquad \max\{\|U\|,\|U^{-1}\|\}\le1+\eta.
\]
Every almost transitive norm is asymptotically transitive. Indeed,
take \(g\in G\) with \(ge\) close to \(x\), choose \(f\in S_{X^*}\)
with \(f(ge)=1\), and put \(U=(I+f(\cdot)(x-ge))g\).
We call \(X\) a Hilbert space when its given norm is induced by an
inner product.

In the survey of Cabello S\'anchez, Ferenczi and Randrianantoanina
\cite[p.~449, Problem~5.5]{cfr}, Cabello S\'anchez asks whether an almost
transitive space admitting a norm-one projection onto a subspace
of finite codimension greater than one must be a Hilbert space.
For real hyperplanes see Randrianantoanina~\cite[Theorem~2.7]{rand}.
Talponen's criterion for real asymptotically transitive spaces
allows projections onto hyperplanes with norms tending to one
\cite[Theorem~2.3 of the preprint]{tal}. For reflexive almost
transitive spaces the finite-codimensional problem is treated
in~\cite[Theorem~1.1 and Corollary~6.2\textup{(1)}]{borz}.
The norms of the projections may tend to one provided the dimensions
of their kernels are positive and uniformly bounded. The same
conclusion holds for separable transitive spaces
\cite[Theorem~1.3]{borz}. Can we dispense with the dimension bound?
The inequality we started with suggests fixing just one direction in
the kernel and letting the range vary with the error.

For \(e\in S_X\) and \(\delta>0\), call a subspace \(Y\)
\emph{admissible} for \((e,\delta)\) if
\begin{equation}\label{eq:one}
                \|y\|\le(1+\delta)\|y+te\|
                      \qquad(y\in Y,\ t\in\F).
\end{equation}
This is Dragomir's approximate Birkhoff--James
orthogonality with relative error \(\delta/(1+\delta)\)
(see Chmieli\'nski~\cite[(3.1)]{chm}). For \(x\ne0\) use
\(e=x/\|x\|\), and for \(x=0\) take every subspace to be admissible.
For a finite-dimensional \(V\subset X\) containing \(e\), let
\(r(V,e,\delta)\) be the least codimension in \(V\) of an admissible
subspace of \(V\). Put
\begin{equation}\label{eq:sections}
 R_n(e,\delta)=R_n^X(e,\delta)=
 \sup_{\substack{e\in V\subset X\\\dim V=n}}r(V,e,\delta),
 \qquad \RR_n(X,\delta)=\sup_{e\in S_X}R_n(e,\delta).
\end{equation}
Write \(p_X\) for the supremum of the Rademacher type exponents
and \(q_X\) for the infimum of the cotype exponents, with
\(\inf\varnothing=\infty\).

\begin{theorem}[Codimension growth]\label{thm:hilbert}
Suppose that \(X\) has an asymptotically transitive norm. Then \(X\) is a
Hilbert space if and only if for each \(\delta>0\) there exists
\(\alpha_\delta<1\) such that, for arbitrarily large \(n\),
\[
               R_n(e,\delta)\le n^{\alpha_\delta}
                   \quad\text{for some }e=e(n,\delta)\in S_X.
\]
In a Hilbert space \(R_n(e,\delta)=1\) for all \(n,e,\delta\).
Otherwise there is \(\delta_X>0\) for which, uniformly in \(e\),
\[
             \lim_{n\to\infty}\frac{\log R_n(e,\delta_X)}{\log n}=1 .
\]
For this tolerance there is a constant \(c_X>0\) such that
\(R_n(e,\delta_X)\ge c_X n\) for all \(n\) and \(e\) whenever \(X\)
fails to be superreflexive, \(p_X<2\), \(q_X>2\), or \(X\) has type \(2\).
\end{theorem}

The direction may be chosen anew for each \(n\) and \(\delta\),
but it must work for every section of that dimension through it.
In fact, asymptotic transitivity gives
\(R_n(e,\delta)=\RR_n(X,\delta)\) for every \(e\)
(Lemma~\ref{lem:direction}), so one may fix \(e\) throughout.
Thus Mazur's rotation problem~\cite[Section~1.1]{cfr} asks
equivalently whether every separable real space with a transitive
norm satisfies the power bound in Theorem~\ref{thm:hilbert}.

For general Banach spaces the power bound on \(\RR_n(X,\delta)\)
for every \(\delta>0\) already implies a bound depending only on
\(X\) and \(\delta\) (Theorem~\ref{thm:global}). If \(X\) fails
to be superreflexive, the absolute estimate
\[
          \RR_n(X,1/500)\ge \frac{n}{40d_{\F}}
                           \qquad(n\ge1)
\]
holds by Theorem~\ref{thm:absolute}. In the superreflexive case, failure
of a uniform bound leads to a family of vectors shortened by
translations in the same direction. A rank estimate relates the codimension
to the type \(2\) constants of finite lists
(Proposition~\ref{prop:ultra}). This estimate has the right order.
In Section~\ref{sec:question} we construct norms for which the
required codimension has order \(n/(1+\log n)\), first in a
prescribed direction for \(0<\delta<1\) and then in every direction
for \(0<\delta\le1/48\) (Theorem~\ref{thm:sharp-example} and
Corollary~\ref{cor:all-directions}). Neither norm is asymptotically transitive.
For asymptotically transitive norms it remains open whether
\(\liminf_n\RR_n(X,\delta)/n=0\) for every \(\delta>0\) suffices
to characterize Hilbert space.

How does a bound on codimension determine the norm? In a transitive
ultrapower we choose isometries \(T_{i,\alpha}\) so that
\(T_{i,\alpha}^{-1}T_{j,\alpha}\) tends to zero in the weak operator
topology for \(i\ne j\). Passing to a subnet and regrouping the
isometric copies gives, for every finite list in the ultrapower,
\[
       \lim_\alpha\Big\|\sum_i T_{i,\alpha}w_i\Big\|^2
                           =\sum_i\|w_i\|^2
\]
by Proposition~\ref{prop:exact}. Applying the codimension bound to repeated copies of three centered vectors
shows that the arithmetic mean of three unit vectors minimizes
the sum of the squared distances. Chelidze's criterion~\cite{chelidze}
now gives the inner product. The sum formula and the three-point
test were motivated by Xiang's work on stable almost transitive
real spaces~\cite[Theorems~1.1 and~1.3, Corollary~1.2 and Lemma~4.1]{xiang}.

We now turn to nonlinear perturbations. For a closed subspace
\(Z\) of finite codimension in \(X\), let \(J_Z:Z\hookrightarrow X\)
denote inclusion. For \(F:\Omega\to X\) defined on \(\Omega\subset Z\),
we call \(J_Z-F\) its \emph{displacement}, suppressing the
restriction of \(J_Z\) to \(\Omega\). A map is \emph{locally compact}
if each point of its domain has a relative neighborhood with
relatively compact image. We ask whether the excess of \(\Lip(F)\)
over one controls the Lipschitz constant of the displacement,
uniformly in the codimension of \(Z\).

\begin{theorem}[Nonlinear rigidity]\label{thm:finite-domain}
Let \(X\) be an infinite-dimensional real or complex asymptotically
transitive Banach space which is not linearly isometric to a Hilbert
space. There is a constant \(c_X>0\) such that for every closed
finite-codimensional subspace \(Z\) of \(X\), every nonempty
relatively open convex subset \(\Omega\) of \(Z\) and every locally
compact Lipschitz mapping \(K:\Omega\to X\),
\begin{equation}\label{eq:lead}
             \Lip(J_Z+K)\ge1+c_X\Lip(K).
\end{equation}
The constant is independent of \(Z\), its codimension, \(\Omega\)
and \(K\). If \(X\) is not superreflexive one may take \(c_X=2^{-28}\).
\end{theorem}

To see where the uniformity comes from, fix distinct \(a,b\in\Omega\)
and write \(D=\|a-b\|\), \(u=(a-b)/D\) and \(v=(F(a)-F(b))/D\)
for \(F=J_Z+K\). For each \(R,\eta>0\) we obtain a finite coloring
of \(RB_X\) such that every difference \(h\) of two points of
the same color satisfies
\[
                 \|v+h\|\le\Lip(F)\|u+h\|+\eta .
\]
We translate short pieces of \([a,b]\) inside \(Z\) and sum the
inequalities along the segment (Lemma~\ref{lem:tel}). A projection
onto \(Z\) enters the choice of subdivision and coloring. When
\(v\ne u\), we choose \(R\) large enough for finite Ramsey theory
to give a same-colored difference that shortens by a fixed amount
under translation in the direction of \(u-v\) (Proposition~\ref{prop:colours}). After rescaling, this
gives a lower bound for \(\Lip(F)-1\) in terms of \(\|v-u\|\).
The decrease is independent of the number of colors, so the
projection norm and the codimension disappear from the estimate.

For a fixed pair of points, how small can \(\Lip(F)\) be if we
prescribe the increment \(F(a)-F(b)\)? On Bochner spaces the same
coloring argument gives a sharp answer, without any transitivity
assumption.

For \(1\le p<\infty\), \(u\in S_X\) and \(v\in X\), put
\begin{equation}\label{eq:Buv}
 B_p(u,v)=\sup_{\E\xi=0}
     \frac{(\E\|v+\xi\|^p)^{1/p}}{(\E\|u+\xi\|^p)^{1/p}},
\end{equation}
where \(\xi\) ranges over finitely supported \(X\)-valued random
variables on auxiliary probability spaces.

\begin{theorem}[Sharp two-point formula]\label{thm:secant}
Let \(X=L^p([0,1];E)\), where \(1\le p<\infty\) and \(E\) is a
nonzero real or complex Banach space. Let \(Z\) be a closed subspace
of finite codimension in \(X\) and let \(\Omega\subset Z\) be nonempty,
relatively open and convex. Fix distinct \(a,b\in\Omega\), set
\(D=\|a-b\|\) and \(u=(a-b)/D\), and prescribe \(v\in X\). Then
\begin{equation}\label{eq:secant}
 \min_{\substack{F:\Omega\to X\ \mathrm{Lipschitz}\\
       F-J_Z\ \mathrm{locally\ compact}\\F(a)-F(b)=Dv}}
          \Lip(F)=B_p(u,v).
\end{equation}
There is an \(A\in\B(X)\) with \(Au=v\), \(\rank_{\F}(A-I)\le1\)
and
\[
                \Lip(A|_\Omega)=\|A|_Z\|=\|A\|=B_p(u,v).
\]
For \(v=0\) one may take a projection with kernel \(\F u\).
Adding a constant allows one to prescribe both endpoint values
with this difference.
\end{theorem}

Each centered law in~\eqref{eq:Buv} gives a lower bound for
\(\Lip(F)\). A supporting functional for the resulting moment
inequality produces the operator \(A\) attaining the minimum.

In particular, the case \(v=0\) connects the two-point formula
to Theorem~\ref{thm:hilbert}. The minimizing projection gives a
hyperplane on which~\eqref{eq:one} holds with factor \(B_p(u,0)\).
This number determines the codimension needed in sections of \(Z\).
For \(\delta>0\) and \(n\ge1\), Theorem~\ref{thm:direction-threshold} gives
\[
 \begin{aligned}
  1+\delta\ge B_p(u,0)&\quad\Longrightarrow\quad R_n^Z(u,\delta)=1,\\
  1+\delta< B_p(u,0)&\quad\Longrightarrow\quad R_n^Z(u,\delta)\ge c_{u,p,\delta}n,
 \end{aligned}
\]
where \(c_{u,p,\delta}>0\) is independent of \(n\) and \(Z\).

If we prescribe only \(\Lip(K)=t\ge0\), the infimum of \(\Lip(J_Z+K)\)
is \(\inf_{u,e\in S_X}B_p(u,u+te)\) by~\eqref{eq:vector-inf}.
For scalar \(L^p\) the minimum is \(\|I-tM\|\), where \(M\)
is the projection onto constants given by integration
(Theorem~\ref{thm:profile}). For arbitrary \(E\) the optimal
coefficient of \(\Lip(K)\) in~\eqref{eq:lead} is the common
Daugavetian index \(\operatorname{daug}(Z)=\operatorname{daug}(X)\)
(Theorem~\ref{thm:vector-profile}).

For \(p\ne2\), on any connected open subset of \(X\) the only
nonexpansive maps with locally compact displacement are restrictions
of translations (Corollaries~\ref{cor:bestcoef} and~\ref{cor:bochner}).
For \(p=2\), write \(X=H\oplus_2Y\), where \(H=L^2([0,1];H(E))\)
and \(H(E)\) is the Hilbert summand of \(E\). Let \(P\) be the
projection onto \(H\). On a nonempty connected open set
\(U\subset X\) the maps in question are precisely
\[
               F(h+y)=g(h)+y+c,
\]
where \(c\in Y\) and \(g:PU\to H\) is nonexpansive with locally
compact displacement (Theorem~\ref{thm:endpoint}). Thus only
translations occur exactly when \(H(E)=\{0\}\). Even then the optimal
coefficient can be zero (Theorem~\ref{thm:slope} and
Corollary~\ref{cor:no-slope}).

What does~\eqref{eq:lead} say about projections? Suppose again that
\(X\) is asymptotically transitive and non-Hilbert. If \(Z\) has
finite codimension in \(X\) and \(P\) projects \(Z\) onto a proper
finite-codimensional subspace of \(Z\), then \(I_Z-P\) has finite
rank and norm at least one. Thus \(\|P\|\ge1+c_X\) by
Theorem~\ref{thm:finite-domain}. Taking \(Z=X\) answers
\cite[Problem~5.5]{cfr}. Even for projections with norms tending to
one we need neither reflexivity nor a uniform codimension bound
(Corollary~\ref{cor:hyperplanes}). Likewise, a surjective linear
isometry fixing a finite-codimensional subspace pointwise must be
the identity. This gives another answer to~\cite[p.~449, Problem~5.4]{cfr}.
For the convex-transitive case see~\cite[Theorem~1.1 and Corollary~1.2]{finiteiso}.

\smallskip
\noindent\textbf{Independent work.}
A.~Tcaciuc~\cite[Theorem~1.2]{tcaciuc} and the author
independently obtained the following estimate by different
methods. For every asymptotically transitive non-Hilbert
space \(X\), there exists a constant \(c_X>0\), depending
only on \(X\), such that
\[
    \|J_Z-K\|\ge 1+c_X\|K\|
\]
for every closed finite-codimensional subspace \(Z\) of \(X\)
and every compact linear operator \(K:Z\to X\).
Both works give affirmative answers to Problems~5.4
and~5.5 in~\cite{cfr}.
In the present paper, this linear estimate is a special case
of Theorem~\ref{thm:finite-domain}, which applies to locally
compact Lipschitz perturbations on arbitrary nonempty
relatively open convex subsets of \(Z\), with a constant
depending only on \(X\).
In particular, both Theorems~1.1 and~1.2 of~\cite{tcaciuc}
follow from Theorem~\ref{thm:finite-domain} and the elementary
properties of orthogonal projections in Hilbert spaces.
\smallskip

Can two distinct isometries differ by a compact operator?
Corollary~\ref{cor:compact} shows that the quotient map modulo
compact operators is bi-Lipschitz on \(G\). Even the quotient
map modulo strictly singular operators is injective on \(G\)
(Proposition~\ref{prop:ss-injective}).

What survives a change of norm? If \(X\) admits an equivalent
almost transitive norm, the algebra \(\B(X)/\mathcal S(X)\)
modulo strictly singular operators is noncommutative
(Theorem~\ref{thm:noncomm}). For asymptotically Hilbertian spaces
the existence of an equivalent asymptotically transitive, almost
transitive or convex-transitive norm is in each case equivalent
to being isomorphic to a Hilbert space
(Theorem~\ref{thm:classification}).

In Section~\ref{sec:hereditary} we apply this criterion to subspaces.
Suppose \(X\) has a basis tight by support and \(Y\subset X\) is a
closed infinite-dimensional subspace. Given finitely many operators on
\(Y\), every closed infinite-dimensional subspace of \(Y\) contains
a further such subspace on which each operator is a scalar multiple
of the inclusion modulo a compact operator. Hence
\(\B(Y)/\mathcal S(Y)\) is commutative (Theorem~\ref{thm:tight}).
For the real weak Hilbert space of
Argyros, Beanland and Raikoftsalis~\cite{abr,abrfull} and its
standard complexification, no infinite-dimensional closed subspace
admits any of the three renormings above
(Theorem~\ref{thm:hereditary}). This answers \cite[p.~451, Problem~5.11]{cfr}.

Section~\ref{sec:local} treats codimension growth in general Banach
spaces. Section~\ref{sec:copies} proves the one-direction criterion
and Theorem~\ref{thm:hilbert}. In Section~\ref{sec:nonlinear} we use
finite partitions to prove Theorem~\ref{thm:finite-domain}.
Section~\ref{sec:examples} proves Theorem~\ref{thm:secant} and
derives sharp bounds for Bochner spaces. Section~\ref{sec:operators}
treats isometries and equivalent norms. Section~\ref{sec:question}
gives examples at the limit of the power criterion.

\section{Growth of codimensions on finite-dimensional sections}\label{sec:local}

A subspace of codimension \(r\) in \(X\) admissible for \((e,\delta)\) gives
\(R_n(e,\delta)\le r\) in~\eqref{eq:sections} by intersection. Conversely, admissible
subspaces on different sections may disagree on their overlaps.
How fast can their codimensions grow and still guarantee a
finite bound on the whole space?

Write \(r_X(e,\delta)\) for the least codimension of a closed
admissible subspace in \(X\), with value \(+\infty\) if there is
none of finite codimension. For \(r\in\N\), write \(\PP_\delta(r)\)
if \(r_X(e,\delta)\le r\) for every \(e\in S_X\).
We impose no symmetry assumption in this section.

\begin{theorem}\label{thm:super}
If for every \(\delta>0\)
\[
               \liminf_{n\to\infty}\frac{\RR_n(X,\delta)}n=0,
\]
then \(X\) is superreflexive and \(p_X=q_X=2\).
\end{theorem}

A power bound gives more.

\begin{theorem}\label{thm:global}
The following conditions are equivalent.
\begin{itemize}
\item[\rm (i)] For every \(\delta>0\) there is \(r_\delta<\infty\)
such that \(X\) satisfies \(\PP_\delta(r_\delta)\).
\item[\rm (ii)] For every \(\delta>0\), \(\sup_n\RR_n(X,\delta)<\infty\).
\item[\rm (iii)] For every \(\delta>0\) there is \(0\le\alpha_\delta<1\)
such that \(\RR_n(X,\delta)\le n^{\alpha_\delta}\) for arbitrarily large \(n\).
\end{itemize}
If these conditions fail, there is \(\delta_X>0\) such that
\begin{equation}\label{eq:gap}
       \lim_{n\to\infty}\frac{\log\RR_n(X,\delta_X)}{\log n}=1.
\end{equation}
In this case \(\RR_n(X,\delta_X)\ge c_X n\) for all \(n\) and some
\(c_X>0\) if \(X\) is not superreflexive, \(p_X<2\), \(q_X>2\),
or \(X\) has type \(2\).
\end{theorem}

To prove the lower bounds we look for vectors whose norms decrease
under translation in the same direction. A decrease in a centered
\(p\)-th moment gives a linear bound on suitable \(\ell_p\)-sums.
In the remaining case we select the vectors from a weakly null net
in an ultrapower, at a cost given by the type \(2\) constants of
finite lists.

\subsection{Passing between sections and the whole space}

\begin{proposition}\label{prop:exactrank}
For every \(e\in S_X\) and \(\delta>0\),
\[
          r_X(e,\delta)=\sup_{n\ge1} R_n(e,\delta).
\]
In particular, \(X\) satisfies \(\PP_\delta(r)\) if and only if
\(\RR_n(X,\delta)\le r\) for every \(n\).
\end{proposition}

\begin{proof}
For any admissible \(L\), approximation of \(v\) by a point of
\(L\) and the triangle inequality give
\begin{equation}\label{eq:transfer}
 \|v\|\le(1+\delta)\|v+te\|+(2+\delta)\dist(v,L)
                         \qquad(v\in X,\ t\in\F).
\end{equation}
Intersection gives \(R_n(e,\delta)\le r_X(e,\delta)\). Suppose
the supremum is \(r<\infty\). Direct the finite-dimensional subspaces
\(F\) containing \(e\) by inclusion and choose admissible
\(L_F\subset F\) of codimension at most \(r\) in \(F\).
For an ultrafilter \(\U\) containing the tails, the seminorm
\(d(v)=\lim_{F\to\U}\dist(v,L_F)\) is bounded by the norm.
Its kernel \(Y\) is closed and admissible by~\eqref{eq:transfer}.
For any \((r+1)\)-dimensional \(E\subset X\), eventually \(E\subset F\).
Choose \(v_F\in S_E\cap L_F\) on this tail. Its norm ultralimit
\(v\) belongs to \(S_E\cap Y\) by compactness and
\(\dist(v,L_F)\le\|v-v_F\|\). Thus \(\codim_X Y\le r\).
\end{proof}

\subsection{The scalar field and finite representability}

Write \(X_{\R}\) for \(X\) with real scalars. If \(X\) is complex,
each \(f\in(X_{\R})^*\) is the real part
of the complex functional \(x\mapsto f(x)-if(ix)\) of equal norm
by rotation. Thus the weak topologies agree.
Lipschitz constants, nonexpansiveness, compactness and local
compactness are metric notions, and accretivity uses only real
parameters \(t>0\).
Every complex automorphism acts on \(X_{\R}\) with the same two
norm bounds, so asymptotic transitivity passes to \(X_{\R}\).
If \(X_{\R}\) is Hilbert, complex polarization of the parallelogram
identity recovers the complex inner product~\cite{jvn}.
For a real space \(V\) we use the complexification \(V_{\C}=V+iV\)
with norm
\[
 \|x+iy\|=\sup_{\theta\in\R}\|x\cos\theta-y\sin\theta\|.
\]
Rotations preserve this norm and it lies between
\(\max\{\|x\|,\|y\|\}\) and \(\|x\|+\|y\|\).

\begin{lemma}\label{lem:comparison}
For complex \(X\), use superscripts \(\R,\C\) for the functions of
\(X_{\R}\) and \(X\), respectively. For every \(e\in S_X\),
\(\delta>0\) and \(n\ge1\),
\begin{equation}\label{eq:comparison}
 \begin{aligned}
 \tfrac12 R_n^{\R}(e,\delta)&\le R_n^{\C}(e,\delta)
                    \le R_{2n}^{\R}(e,\delta),\\
 \tfrac12 \RR_n^{\R}(X,\delta)&\le \RR_n^{\C}(X,\delta)
                    \le \RR_{2n}^{\R}(X,\delta).
 \end{aligned}
\end{equation}
On the whole space, a fixed factor \(C\ge1\) in place of \(1+\delta\)
is feasible on a finite-codimensional subspace over one field if and
only if it is feasible over the other.
\end{lemma}

\begin{proof}
A complex subspace of complex codimension \(k\) has real codimension
\(2k\), by taking the realification of its quotient. Conversely, for
a real subspace \(Y\) of real codimension \(m\), its complex part
\(Y_c=Y\cap iY\) is the kernel of the real map
\(x\mapsto(x+Y,ix+Y)\) into two copies of \(X_{\R}/Y\). Thus
\(\codim_{\C}Y_c\le m\). If the real inequality holds on \(Y\),
apply it to \(e^{-i\theta}y\in Y\) and \(|t|\) for \(y\in Y_c\)
and \(t=|t|e^{i\theta}\). This gives the complex inequality on
\(Y_c\) with the same factor. These arguments prove the last
assertion and work inside any complex section.

Every real \(n\)-section through \(e\) lies in a complex \(n\)-section,
by extending its complex span. Intersecting an admissible complex
subspace with the real section costs at most twice its complex
codimension. Conversely, view a complex \(n\)-section as a real
\(2n\)-section and take the complex part of an admissible real
subspace as above. Taking suprema proves both lines.
\end{proof}

For each fixed \(\delta\), setting \(n=\lfloor m/2\rfloor\) for
\(m\ge2\) gives \(\RR_n(X,\delta)\le\RR_m(X_{\R},\delta)
\le2\RR_m(X,\delta)\) by intersection and~\eqref{eq:comparison}
when \(X\) is complex. Since \(2n\le m\le3n\), the zero lower limit
of the ratio passes either way, and a power bound loses at most
\(\max\{2,3^\alpha\}\), absorbed on a tail by any exponent in
\((\alpha,1)\). Both exponent and subsequence may depend on \(\delta\).

For lower bounds it suffices to find sections up to arbitrarily
small distortion.
A space \(W\) is \emph{finitely representable} in \(Z\) if for each
finite-dimensional \(E\subset W\) and \(\eta>0\) some \(\F\)-linear
\(L:E\to Z\) satisfies \(\|v\|\le\|Lv\|\le(1+\eta)\|v\|\) on \(E\).

\begin{lemma}\label{lem:limit}
The property \(\PP_\delta(r)\) passes to subspaces. Let \(E\) be a
finite-dimensional vector space over \(\F\) and \(L_\alpha:E\to Z_\alpha\)
linear maps into spaces satisfying \(\PP_\delta(r)\). If
\(\|L_\alpha v\|\) converges to a norm \(p(v)\) for every \(v\in E\),
then \((E,p)\) satisfies \(\PP_\delta(r)\).
In particular, every finite-dimensional subspace of a space finitely
representable in \(Z\) inherits \(\PP_\delta(r)\) from \(Z\).
\end{lemma}

\begin{proof}
The first assertion follows by intersection. For \(0\ne h\in E\),
eventually \(L_\alpha h\ne0\). Pull back admissible subspaces of
codimension at most \(r\) for that direction under \(L_\alpha\).
For a fixed inner product on \(E\), the corresponding orthogonal projections \(P_\alpha\)
admit a subnet converging to a projection \(P\) of rank at least
\(\dim E-r\). The \(L_\alpha\) are eventually uniformly bounded
by testing a basis. Thus for \(v\in PE\),
\[
 p(v)=\lim_\alpha\|L_\alpha P_\alpha v\|
 \le(1+\delta)\lim_\alpha\|L_\alpha(P_\alpha v+th)\|
 =(1+\delta)p(v+th).
\]
Taking embeddings with distortion tending to one proves the last assertion.
\end{proof}

In particular, if \(Z\) is finitely representable in \(X\), then
for every \(m\)-dimensional \(F\subset Z\), every \(e\in S_F\) and
every \(n\ge m\),
\begin{equation}\label{eq:transferrank}
                   r(F,e,\delta)\le \RR_n(X,\delta).
\end{equation}
Indeed, enlarge the image of \(F\) under each almost isometric embedding
to an \(n\)-dimensional subspace of \(X\) and apply Lemma~\ref{lem:limit}.

Recall that \(X\) is superreflexive if every Banach space finitely
representable in \(X\) is reflexive. Each ultrapower \(X^\U\), with
norm \(\|[x_j]\|=\lim_\U\|x_j\|\), is finitely representable in \(X\).
Indeed, representatives of a basis of a finite-dimensional section
give uniformly bounded coordinate maps. Test a finite net on its
unit sphere to obtain almost isometric embeddings.

Superreflexivity is unchanged by realification.
If a real Banach space \(W\) is finitely representable
in \(X_{\R}\), index embeddings \(L_{E,j}:E\to X_{\R}\) by the
finite-dimensional real subspaces \(E\) of \(W\) and \(j\in\N\),
with \(\|v\|\le\|L_{E,j}v\|\le(1+1/j)\|v\|\) on \(E\).
Set \(L_{E,j}v=0\) off \(E\). For an ultrafilter containing
the tails in the product order, \(v\mapsto[L_{E,j}v]\) is a
real-linear isometry into an ultrapower of \(X\). Thus
superreflexivity of \(X\) implies reflexivity of \(W\). The converse
follows by restricting scalars in the finite-dimensional embeddings.

\subsection{Linear lower bounds from centered distributions}

In \(\ell_p^n\) the first coordinate direction admits a hyperplane.
Translation along \(\one_n=(1,\ldots,1)\) changes every coordinate
by the same amount. How many constraints are needed to prevent
such a translation from decreasing the \(p\)-th moment?

\begin{lemma}\label{lem:matrix}
Let \(F\) be a Banach space over \(\F\) and let \(\xi\) be a strongly
measurable random variable with values in \(B_F\) and Bochner
mean zero. Let \(z\in F\setminus\{0\}\), \(1\le p<\infty\) and
\(\delta>0\). If \(N\ge1\) and \(L\subset\ell_p^N(F)\) is a subspace
admissible for the direction \((z,\ldots,z)\) with tolerance
\(\delta\), then
\[
   d_{\F}\codim L\ge N\big(\E\|\xi\|^p-(1+\delta)^p\E\|\xi+z\|^p\big).
\]
\end{lemma}

For finite laws, compare the bound for separable objectives of
Udell and Boyd~\cite[Theorem~1]{ub}. The reduction to at most
\(N+d_{\F}\codim L\) positive entries also follows from Bi and
Tang~\cite[Corollary~2.7]{bt} by taking real quotient coordinates
and the negative objective as the final coordinate.

\begin{proof}
Suppose \(r=d_{\F}\codim L<\infty\), and put
\(\Phi(v)=\|v\|^p-(1+\delta)^p\|v+z\|^p\).
First let \(\xi\) take values \(v_j\) with masses \(\pi_j\),
\(1\le j\le m\). Maximize \(\sum_{i,j}\theta_{ij}\Phi(v_j)\)
over nonnegative \(N\times m\) matrices with row sums one and
\((b_i)_i\in L\), where \(b_i=\sum_j\theta_{ij}v_j\).
Taking every row equal to \((\pi_j)_j\) gives \(b_i=0\), so
the maximum is at least \(N\E\Phi(\xi)\).

The quotient by \(L\) imposes at most \(r\) further real linear
equations. At an extreme maximizer of this compact polytope
at most \(N+r\) entries are positive, since a linear dependence
on the support would allow perturbations of either sign.
Hence at most \(r\) rows have several positive entries.
Convexity of \(v\mapsto\|v+z\|^p\) gives
\[
 \sum_j\theta_{ij}\Phi(v_j)-\Phi(b_i)
 \le \sum_j\theta_{ij}\|v_j\|^p-\|b_i\|^p\le1.
\]
The left side vanishes on every row with a single positive entry.
Summing and using admissibility with translate \((z,\ldots,z)\)
gives \(N\E\Phi(\xi)\le\sum_i\Phi(b_i)+r\le r\).

In general take simple \(s_j\to\xi\) in \(L^p(F)\).
The conditional means \(\xi_j=\E(\xi\mid\sigma(s_j))\) are centered,
take values in \(B_F\) and satisfy \(\|\xi_j-\xi\|_p\le2\|s_j-\xi\|_p\)
by Jensen's inequality. Pass to the limit in both moments.
\end{proof}

\begin{proposition}\label{prop:law}
Let \(1\le p<\infty\) and let \(\zeta\) be a bounded centered
\(\F\)-valued random variable such that for some \(t\in\F\) and \(\delta>0\)
\begin{equation}\label{eq:lawgap}
     (\E|\zeta|^p)^{1/p}>(1+\delta)(\E|\zeta+t|^p)^{1/p}.
\end{equation}
Then \(r(\ell_p^n,n^{-1/p}\one_n,\delta)\ge cn\) for all \(n\),
where one may take
\[
 c=\frac{\E|\zeta|^p-(1+\delta)^p\E|\zeta+t|^p}
          {d_{\F}\|\zeta\|_\infty^p}>0.
\]
Consequently, if \(\ell_p\) is finitely representable in \(X\) with
\(p\ne 2\), some \(\delta>0\) and \(c>0\) give
\(\RR_n(X,\delta)\ge cn\) for every \(n\).
\end{proposition}

\begin{proof}
By~\eqref{eq:lawgap}, \(D=\|\zeta\|_\infty>0\) and \(t\ne0\).
Apply Lemma~\ref{lem:matrix} to \(\zeta/D,t/D\), since scaling a
direction leaves the admissible subspaces unchanged.

For the second assertion, give \(1,-2\) masses \(2/3,1/3\).
This centered law works over both fields. For real \(t\), the
function \(h(t)=\E|\zeta+t|^p\) has
\(h'(0)=p(2-2^{p-1})/3\ne0\) for \(p\ne2\), including \(p=1\).
Choose \(t\) with \(0<h(t)<h(0)\) and
\(0<\delta<(h(0)/h(t))^{1/p}-1\) in~\eqref{eq:lawgap}.
Now use~\eqref{eq:transferrank}.
\end{proof}

Type and cotype determine which scalar tests we shall use.
For a finite list \(z=(z_i)_{i=1}^N\) in \(X\), put
\(S(z)=(\E\|\sum_i\sigma_i z_i\|^2)^{1/2}\), where the \(\sigma_i\)
are independent Rademacher variables. We use the type \(s\) and
cotype \(q\) inequalities in the form
\[
 C_q^{-1}\Big(\sum_i\|z_i\|^q\Big)^{1/q}
 \le S(z)\le T_s\Big(\sum_i\|z_i\|^s\Big)^{1/s}
\]
for \(1\le s\le 2\le q<\infty\) whenever \(X\) has the corresponding
type and cotype. Write \(\TT_N(X)\) for the optimal type \(2\)
constant on lists of length \(N\). The inequalities pass to every
space finitely representable in \(X\) by approximation on finite
lists. If \(p_X=2\), comparison of the scalar norms gives
\begin{equation}\label{eq:typegrowth}
     \TT_N(X)\le T_s N^{1/s-1/2}\quad(1<s<2),
               \qquad \TT_N(X)=N^{o(1)} .
\end{equation}
The signs are real, so all these constants agree on \(X\)
and \(X_{\R}\).
By the Maurey--Pisier theorem~\cite[Theorem~2.3]{mp}
(see also \cite[Remark~2.2]{dr}), the real spaces \(\ell_{p_X}\)
and \(\ell_{q_X}\) are finitely representable in \(X_{\R}\).
If \(q_X=\infty\), use the real isometry
\(a\mapsto(\sum_i\varepsilon_i a_i)_{\varepsilon\in\{-1,1\}^N}\)
of \(\ell_1^N\) into \(\ell_\infty^{2^N}\).
Thus if \(p_X<2\) or \(q_X>2\), some real \(\ell_p\) with
\(1\le p<\infty\), \(p\ne2\), is finitely representable in \(X_{\R}\).

\subsection{A hexagonal plane in non-superreflexive spaces}

For every square-integrable centered scalar variable,
\(\E|\zeta+t|^2=\E|\zeta|^2+|t|^2\). Thus when \(p_X=q_X=2\)
the scalar test gives no obstruction. To decrease the second
moment we use the real plane \(H=(\R^2,r)\), where
\(r(s,t)=\max\{|s|,|t|,|s-t|\}\). This plane will also give vectors
with small averages in Section~\ref{sec:nonlinear}.

\begin{proposition}\label{prop:hexagon}
If a real Banach space \(X\) is not superreflexive, there is a finite
\(p\in[p_X,q_X]\) such that \(\ell_p(H)\) is finitely representable
in \(X\). In particular, when \(p_X=q_X=2\), one can take \(p=2\).
\end{proposition}

\begin{proof}
If \(p_X=1\), use the isometry \((s,t)\mapsto(s,t,s-t)/2\)
of \(H\) into \(\ell_1^3\). Thus \(\ell_1(H)\) embeds in
\(\ell_1\), which is finitely representable in \(X\).
If \(q_X=\infty\), take \(p=2\), since every finite-dimensional
space embeds almost isometrically in some \(\ell_\infty^m\) by a
finite norming set and Maurey--Pisier applies.

Suppose now that \(p_X>1\) and \(q_X<\infty\), and fix \(q>q_X\).
The triple \(s,t-s,-t\) has zero sum and maximum modulus \(r(s,t)\).
We repeat this triple in a basis allowing adjacent coefficients
of like sign to merge. Repetition makes the two endpoint errors
small relative to the norm of the block.

\smallskip
\noindent\emph{Repeated pairs.}
Some nonreflexive space is finitely representable in \(X\).
By the Brunel--Sucheston construction~\cite{bsj,bse} as formulated by
Ostrovskii and Randrianantoanina~\cite[Lemma~2.2 and Theorem~2.3]{or},
the same is true of a space \(W\) with an equal-signs-additive basis \((v_i)\).
Replacing adjacent coefficients by their sum and zero preserves the
norm for like signs and cannot increase it for arbitrary signs.
Inserting zeros preserves the norm by spreading invariance.

For finite lists \(a,b\), write \(a\otimes b\) for the concatenation
of the lists \(a_l b\). Put
\[
 d_i=v_{2i-1}-v_{2i},\qquad
 \rho(a)=\Big\|\sum_i a_i d_i\Big\|,\qquad
 F_h(a)=\rho(a\otimes\one_h),
\]
where \(\one_h\) is the list of \(h\) ones. Combining opposite
coefficients shows that deletion of any set of pairs is contractive.
Thus \(\rho\) is invariant under insertion of zeros, coordinate
multipliers in \([0,1]\) are contractive by convexity, and sign
changes have norm at most two. Split \(a\otimes\one_h\) into \(h\)
lists, one for each position in every run of \(h\) equal entries.
Each has norm \(\rho(a)\), and every signed sum of these lists
has norm at most \(2 F_h(a)\). Cotype \(q\) in \(W\) therefore gives
\[
                 \rho(a)\le 2 C_q h^{-1/q} F_h(a).
\]

\smallskip
\noindent\emph{Choosing a scalar exponent.}
For fixed \(h\), the sequence
\(D_l=\sum_{i=(l-1)h+1}^{lh}d_i\) has infinite-dimensional span.
Apply Krivine's theorem in Rosenthal's formulation~\cite{roskriv}.
Finite cotype excludes block finite representability of \(c_0\)
even after permutation, since this would give uniform copies of
\(\ell_\infty^k\) in \(W\) for all \(k\). Thus for some finite \(p_h\), each
\(k\) and \(\eta>0\) admit finitely supported lists \(b^1,\ldots,b^k\)
with successive supports satisfying, after common rescaling,
\begin{equation}\label{eq:hex-block}
  |u|_{p_h}\le F_h\Big(\sum_{j=1}^k u_j b^j\Big)
                   \le(1+\eta)|u|_{p_h}\qquad(u\in\R^k).
\end{equation}
Here \(|\cdot|_p\) denotes the scalar \(\ell_p\) norm.
Testing the type and cotype inequalities on the \(k\) block
vectors gives \(k^{1/q}/C_q\le(1+\eta)k^{1/p_h}\) and
\(k^{1/p_h}\le(1+\eta)T_s k^{1/s}\) for \(1\le s<p_X\) and \(q>q_X\).
Letting \(k\to\infty\) gives \(p_X\le p_h\le q_X\).

\smallskip
\noindent\emph{Replacing each scalar block by a copy of \(H\).}
For \(w=(w_j)_{j=1}^k\in H^k\), \(w_j=(s_j,t_j)\), and
\(l\in\operatorname{supp} b^j\), fill \(3h\) consecutive positions of
\((v_i)\) with \(h\) copies of the triple
\begin{equation}\label{eq:hex-triple}
                    b_l^j(s_j,t_j-s_j,-t_j).
\end{equation}
Order these groups by \(l\) and denote the resulting vector by \(Bw\).
Omit the multiplier \(b_l^j\) temporarily and put \(r_j=r(s_j,t_j)\).
A triple with a zero or adjacent entries of like sign reduces to
\(\epsilon_j(r_j,-r_j)\) for some sign \(\epsilon_j\).
Otherwise it is \(\epsilon_j(\alpha,-r_j,\beta)\), with
\(\alpha,\beta>0\) and \(\alpha+\beta=r_j\).
Merging like signs between successive triples in this group gives,
up to the same sign,
\[
        (\alpha,-r_j,r_j,-r_j,\ldots,r_j,-r_j,\beta).
\]
Compared with \(h\) pairs \((r_j,-r_j)\) followed by zero, the only
errors are \(-\beta,\beta\) at the endpoints. These reductions
are valid for either sign of \(b_l^j\) and require no merging
between groups.

Set \(a=\sum_j\epsilon_j r_j b^j\). The comparison vector has norm
\(F_h(a)\). After deleting zeros, the endpoint errors occur in pairs
\((-\theta_l a_l,\theta_l a_l)\), where \(\theta_l=\beta/r_j\) in
the second case and \(\theta_l=0\) otherwise. Their norm is
\(\rho((\theta_l a_l)_l)\le\rho(a)\) by coordinatewise contraction. Hence
\[
          \big|\|Bw\|-F_h(a)\big|\le 2C_q h^{-1/q} F_h(a).
\]
The signs enter only the norm computation, since \(B\) is linear
by~\eqref{eq:hex-triple}. By~\eqref{eq:hex-block}, \(F_h(a)\) lies
between \(|(r_j)|_{p_h}\) and \((1+\eta)|(r_j)|_{p_h}\).
Take a subsequence with \(p_h\to p\in[p_X,q_X]\). For fixed \(k\),
let \(h\to\infty\) along it and \(\eta\downarrow0\).
The scalar norms converge uniformly on bounded sets in \(\R^k\),
giving almost isometric embeddings of \(\ell_p^k(H)\) into \(W\)
and hence into \(X\). Coordinate truncations converge uniformly
on finite-dimensional unit spheres in \(\ell_p(H)\).
\end{proof}

A three-point law on \(H\) now gives a uniform decrease for
\(1\le p\le4\). For larger \(p\) a two-point law on a line suffices.

\begin{theorem}\label{thm:absolute}
Every non-superreflexive Banach space \(X\) satisfies
\[
     \RR_n(X,1/500)\ge\frac{n}{40d_{\F}}\qquad(n\ge1).
\]
Thus the lower bound is \(n/40\) over \(\R\) and \(n/80\) over \(\C\).
\end{theorem}

\begin{proof}
Work first over \(\R\). Take \(p,H\) from Proposition~\ref{prop:hexagon}
and put \(a=\|\xi\|_{L^p(H)}\), \(b=\|\xi+z\|_{L^p(H)}\).
For \(1\le p\le4\) take
\[
  \xi=\begin{cases}
       (3/4,-1/4)&\text{with probability }3/8,\\
       (-1/4,3/4)&\text{with probability }3/8,\\
       (-3/4,-3/4)&\text{with probability }1/4,
       \end{cases}
  \qquad z=(1/4,1/4).
\]
Each coordinate has mean \((3/8)(1/2)-(1/4)(3/4)=0\).
The norms change from \(1,1,3/4\) to \(1,1,1/2\), so
\[
  a^p-b^p=\tfrac14(3/4)^p\big(1-(2/3)^p\big)\ge1/16.
\]
Indeed \(1-(2/3)^p\) is positive and concave for \(p>0\), so
the product is log-concave. Its values including the factor
\(1/4\) at \(p=1,4\) are \(1/16,65/1024\), respectively.
Since \(b\le1\) and \(1.002^4-1<0.0081\), we have
\(a^p-1.002^p b^p>1/20\).

For \(p\ge4\) take \(1,-1/3\) on a unit direction in \(H\) with
probabilities \(1/4,3/4\) and translate by \(-1/3\). The mean is
zero and \(b=2/3\), so the gap is at least
\[
       1/4-(2.004/3)^4=1/4-(167/250)^4>1/20 .
\]
Both laws are supported in \(B_H\). For \(n\ge2\) use
Lemma~\ref{lem:matrix} on \(\ell_p^{\lfloor n/2\rfloor}(H)\)
and~\eqref{eq:transferrank} in dimension \(2\lfloor n/2\rfloor\le n\).
Then \(40\RR_n(X,1/500)>2\lfloor n/2\rfloor\ge n-1\).
The left side is an integer, and \(\RR_1=1\).
For complex \(X\) apply this to \(X_{\R}\) and use the lower
bound in~\eqref{eq:comparison}.
\end{proof}

\begin{proof}[Proof of Theorem~\ref{thm:super}]
Theorem~\ref{thm:absolute} gives superreflexivity.
If \(p_X<2\) or \(q_X>2\), Maurey--Pisier and
Proposition~\ref{prop:law} applied over \(\R\) give
\(\RR_n(X_{\R},\delta)\ge cn\) for all \(n\) at some fixed
\(\delta,c>0\). Thus \(\RR_n(X,\delta)\ge cn/d_{\F}\)
by~\eqref{eq:comparison}, again contradicting the hypothesis.
\end{proof}

\subsection{Unbounded codimensions in superreflexive spaces}

It remains to treat superreflexive spaces with \(p_X=q_X=2\).
If all columns of \(H:\ell_2^k\to Z\) shorten by a fixed amount,
the preimage of an admissible subspace must stay away from each
coordinate vector. This requires only an upper bound on \(\|H\|\).

\begin{lemma}\label{lem:rank}
Let \(Z\) be finitely representable in \(X\), let \(0\ne x\in Z\)
and let \(H:\ell_2^k\to Z\) be linear with \(\|H\|\le M\).
Suppose \(d>0\) and for each \(i\) there is \(t_i\in\F\) such that
\[
        \|He_i\|-(1+\delta)\|He_i+t_i x\|\ge d.
\]
Then for \(F=\operatorname{span}(\{x\}\cup H\F^k)\),
\[
 \RR_{k+1}(X,\delta)\ge r(F,x,\delta)
       \ge k\left(\frac{d}{(2+\delta)M}\right)^2 .
\]
\end{lemma}

\begin{proof}
Choose an admissible \(L\subset F\) of codimension \(r=r(F,x,\delta)\)
for direction \(x\).
The orthogonal projection \(Q\) of \(\ell_2^k\) onto \((H^{-1}L)^\perp\)
has rank at most \(r\), independently of whether \(H\) is injective.
Since \(\sum_i|Qe_i|_2^2=\tr Q\le r\), some \(|Qe_i|_2\le\sqrt{r/k}\).
Apply~\eqref{eq:one} to \(H(I-Q)e_i\in L\) to obtain
\[
       d\le(2+\delta)\|HQe_i\|\le (2+\delta)M\sqrt{r/k}.
\]
Use~\eqref{eq:transferrank} with \(n=k+1\).
\end{proof}

We can control \(\|H\|\) by choosing its columns from a weakly null
net. We also bound sums over subsets \(J\) with indicator \(\one_J\).

\begin{lemma}\label{lem:weakselect}
Let \((u_\alpha)\) be a weakly null net in \(B B_X\), where
\(B>0\), and suppose \(X\) has type \(s\) with constant \(T_s\),
\(1\le s\le2\). For every \(N\ge1\) one can select
\(u_1,\ldots,u_N\) from the net so that \(L v=\sum_i v_i u_i\)
satisfies
\begin{equation}\label{eq:weakbound}
 \|L:\ell_2^N\to X\|\le4 B\TT_N(X),\qquad
 \|L\one_J\|\le4 B T_s |J|^{1/s}
               \quad(J\subset\{1,\ldots,N\}).
\end{equation}
\end{lemma}

\begin{proof}
Take an ultrafilter \(\U\) containing all tails of the net and put
\[
 q(v)=\lim_{\alpha_1\to\U}\cdots\lim_{\alpha_N\to\U}
                 \Big\|\sum_{i=1}^N v_i u_{\alpha_i}\Big\|.
\]
Here \(v\in\F^N\). Deleting a coordinate is contractive for \(q\). Indeed,
fix the earlier indices and take the later limits with a free
vector \(w\) in place of \(v_i u_{\alpha_i}\). The resulting
function of \(w\) is convex and Lipschitz, hence weakly lower
semicontinuous. Its value at zero is at most its limit along
\(v_i u_{\alpha_i}\). Now take the earlier limits.

A change of real signs is a difference of two coordinate projections,
also for complex coefficients. The type estimates pass through
the finite Rademacher average, so
\[
 q(v)\le2\big(\E_\sigma q((\sigma_i v_i)_i)^2\big)^{1/2}
   \le 2B\min\{\TT_N(X)|v|_2,T_s|v|_s\}.
\]
The iterated limit is an ultralimit over tuples, and the seminorms
before passage to the limit are \(B\sqrt N\)-Lipschitz in the
norm \(|\cdot|_2\). A finite net on the unit sphere of \(\ell_2^N(\F)\) gives
one tuple with \(\|Lv\|\le q(v)+B|v|_2\) for all \(v\).
Since \(s\le2\) and both type constants are at least one, this
implies~\eqref{eq:weakbound}.
\end{proof}

When \(\PP_{\delta_0}(j)\) fails for every \(j\), the direction
witnessing failure may depend on \(j\). To obtain a net for a
single direction we pass to an ultrapower.

\begin{proposition}\label{prop:ultra}
Suppose \(X\) is superreflexive and, for some \(\delta_0>0\), fails
\(\PP_{\delta_0}(j)\) for every positive integer \(j\).
For \(0<\delta<\delta_0\) put \(d=1-(1+\delta)/(1+\delta_0)\). Then
\begin{equation}\label{eq:critical}
       \RR_{k+1}(X,\delta)\ge
            \frac{d^2 k}{16(2+\delta)^2\TT_k(X)^2}\qquad(k\ge1).
\end{equation}
\end{proposition}

\begin{proof}
Choose \(e_j\in S_X\) so that every subspace \(Y\subset X\) of
codimension at most \(j\) contains \(u\in S_Y\) with
\begin{equation}\label{eq:badsection}
         \|u+t e_j\|<(1+\delta_0)^{-1}\qquad\text{for some }|t|\le 2 .
\end{equation}
This follows by normalizing a violating vector and using the reverse
triangle inequality.

Let \(Z=X^\U\) for a free ultrafilter on \(\N\) and put
\(e=[e_j]\). As \(Z\) is finitely representable in \(X\), it is
reflexive. By coordinatewise Hahn--Banach the functionals
\([x_j]\mapsto\lim_\U f_j(x_j)\) for bounded sequences in \(X^*\)
form a norming linear subspace of \(Z^*\). It is norm dense since
otherwise a nonzero element of \(Z^{**}=Z\) would annihilate it.

Direct finite sets \(\lambda\) of such sequences by inclusion.
For \(j\ge|\lambda|\) choose \(u_j^\lambda,t_j^\lambda\)
by~\eqref{eq:badsection} on the intersection of the kernels of
the \(j\)-th coordinates, using a unit vector and zero for smaller
\(j\). Put \(u_\lambda=[u_j^\lambda]\in S_Z\) and
\(t_\lambda=\lim_\U t_j^\lambda\).
Then \(\|u_\lambda+t_\lambda e\|\le(1+\delta_0)^{-1}\).
Each of the norming functionals vanishes eventually on \(u_\lambda\),
so \(u_\lambda\rightharpoonup0\) by norm density.

For each \(k\) apply Lemma~\ref{lem:weakselect} in \(Z\) with
\(B=1\), \(s=1\) and \(N=k\). The resulting map
\(H:\ell_2^k\to Z\) has \(\|H\|\le4\TT_k(Z)\le4\TT_k(X)\) and
\[
 \|He_i\|-(1+\delta)\|He_i+t_{\lambda_i}e\|
 \ge 1-(1+\delta)/(1+\delta_0)=d ,
\]
since \(He_i=u_{\lambda_i}\). Lemma~\ref{lem:rank} now
gives~\eqref{eq:critical}.
\end{proof}

\begin{proof}[Proof of Theorem~\ref{thm:global}]
Proposition~\ref{prop:exactrank} gives the equivalence of
{\rm (i)} and {\rm (ii)}. A finite bound at fixed \(\delta\)
implies {\rm (iii)} with \(\alpha_\delta=1/2\) for all large \(n\).
Suppose {\rm (i)} fails. The proof of Theorem~\ref{thm:super}
gives the stated linear bound for all \(n\) at some fixed tolerance
unless \(X\) is superreflexive with \(p_X=q_X=2\).
In this case fix \(\delta_0>0\) witnessing the failure, put
\(\delta_X=\delta_0/2\) and apply~\eqref{eq:critical} with \(k=n-1\).
For \(n\ge2\), since \(n-1\ge n/2\),
\[
  c_X n/\TT_{n-1}(X)^2\le\RR_n(X,\delta_X)\le n .
\]
This gives a linear bound if \(X\) has type \(2\), also at \(n=1\)
after reducing \(c_X\). In every case~\eqref{eq:typegrowth} or the
linear bound gives~\eqref{eq:gap}, which excludes {\rm (iii)} along
any unbounded sequence for this single \(\delta_X\).
\end{proof}

\section{A Hilbert space criterion from one direction}\label{sec:copies}

To prove Theorem~\ref{thm:hilbert}, we first ask what happens
when the bound on the codimension is independent of the dimension.
The resulting criterion will also be used in
Section~\ref{sec:nonlinear}.

\begin{proposition}\label{cor:one}
For an asymptotically transitive norm, \(X\) is a Hilbert space
if and only if \(r_X(e,\delta)<\infty\) for some \(e\in S_X\)
and every \(\delta>0\).
\end{proposition}

Asymptotic transitivity will allow us to pass from one direction
to all directions. Theorem~\ref{thm:global} then reduces the power
bound to the hypothesis of Proposition~\ref{cor:one}. The difficulty
in proving the proposition is that the type and cotype constants
may diverge as the exponents approach two. We form sums of
isometric copies in a transitive ultrapower and regroup the
summands to eliminate these constants.

\subsection{From one direction to a transitive ultrapower}

\begin{lemma}\label{lem:direction}
If \(X\) has an asymptotically transitive norm, then
\(R_n(e,\delta)=\RR_n(X,\delta)\) for every \(e\in S_X\), \(n\ge1\)
and \(\delta>0\).
\end{lemma}

\begin{proof}
Fix \(x\in S_X\) and an \(n\)-dimensional section \(F\) through \(x\).
Choose automorphisms \(U_j\) sending \(x\) to \(e\) with both norm
bounds tending to one. Pull back admissible subspaces of \(U_j F\)
for \(e\) of codimension at most \(R_n(e,\delta)\). Since
\(\|U_j v\|\to\|v\|\) on \(F\), the projection argument in
Lemma~\ref{lem:limit} gives \(r(F,x,\delta)\le R_n(e,\delta)\).
Take the supremum over \(F\) and \(x\).
\end{proof}

In particular, Theorem~\ref{thm:absolute} gives
\(R_n(e,1/500)\ge n/(40d_{\F})\) in every direction if \(X\) is
asymptotically transitive and fails to be superreflexive.
Also \(r_X(x,\delta)=\sup_n R_n(e,\delta)=r_X(e,\delta)\)
for all \(x,e\in S_X\) by Proposition~\ref{prop:exactrank}.
Thus the hypothesis on \(e\) in Proposition~\ref{cor:one} yields
\(\PP_\delta(r_\delta)\) for \(r_\delta=r_X(e,\delta)<\infty\)
without changing the tolerance.

Let \(Z=X^\U\) for a free ultrafilter on \(\N\). Any two unit vectors
of \(Z\) have representatives in \(S_X\). Coordinatewise automorphisms
mapping the first representatives to the second with both bounds at
most \(1+1/j\) induce a surjective isometry of \(Z\). Thus \(Z\) is
transitive. By finite representability, \eqref{eq:transferrank} and
the diagonal embedding, \(\RR_n(Z,\delta)=\RR_n(X,\delta)\).
Hence \(Z\) inherits \(\PP_\delta(r_\delta)\) by
Proposition~\ref{prop:exactrank}.

\subsection{Choosing isometries by weak operator convergence}

After applying the inverse isometry of one summand, we want all
other summands to tend weakly to zero. Orbit density gives weak
approximation to zero one vector at a time. To handle finite lists,
we use compactness in the weak operator topology (\(\mathrm{WOT}\)),
in a form also needed in Section~\ref{sec:operators}.

\begin{lemma}\label{lem:wot-zero}
Let \(W\) be an infinite-dimensional reflexive real or complex Banach
space and let \((G_j)_{j\ge1}\) be a decreasing sequence of subsets
of \(\B(W)\) with uniformly bounded union. Suppose that for each
\(j\) some \(k\) satisfies \(G_kG_k\subseteq G_j\) and that zero
belongs to the weak closure of \(G_jx\) for every \(j\) and \(x\in W\).
Then zero belongs to the weak operator closure of every \(G_j\).
\end{lemma}

\begin{proof}
Take closures in the weak operator topology. By reflexivity,
bounded closed operator balls are compact in this topology, as
closed subsets of products of weakly compact balls in \(W\).
Thus \(S=\bigcap_j\overline{G_j}\) is compact. Separate continuity
of multiplication gives
\(\overline{G_k}\,\overline{G_k}\subseteq\overline{G_j}\)
whenever \(G_kG_k\subseteq G_j\), so \(S\) is a semigroup.
For each \(x\), the sets \(\{A\in\overline{G_j}:Ax=0\}\) are
nonempty by compactness and the orbit assumption. They are nested,
so some member of \(S\) annihilates \(x\). Successively multiplying
on the left to annihilate the current image of the next vector
does this for any finite list. Compactness gives \(0\in S\).
\end{proof}

For the construction and identification of the sums, let \(Z\)
be any infinite-dimensional almost transitive space satisfying \(\PP_\delta(r_\delta)\) for
every \(\delta>0\) with \(r_\delta<\infty\). This includes the
ultrapower above. Proposition~\ref{prop:exactrank} and
Theorem~\ref{thm:super} give superreflexivity and \(p_Z=q_Z=2\).
Fix \(e\in S_Z\) and write \(G=\Iso(Z)\).

\begin{lemma}\label{lem:two}
There is a net in \(G\) with \(g_\alpha\wot0\) and
\(g_\alpha^{-1}\wot0\). For each \(N\ge1\) there are nets
\(T_{1,\alpha},\ldots,T_{N,\alpha}\) in \(G\) satisfying
\begin{equation}\label{eq:separation}
         T_{i,\alpha}^{-1}T_{j,\alpha}\wot0
                    \qquad(1\le i,j\le N,\ i\ne j).
\end{equation}
\end{lemma}

\begin{proof}
Apply Lemma~\ref{lem:wot-zero} with \(G_j=G\). Indeed, every
orbit is dense in its sphere, whose weak closure contains zero
by infinite dimensionality. The closure of
\(\{(g,g^{-1}):g\in G\}\) in the product weak operator topology
is a compact semigroup under \((A,B)(C,D)=(AC,DB)\) by separate
continuity. Its first projection contains zero, so it contains
some \((0,B)\) and, by symmetry, \((B,0)\). Their product is
\((0,0)\), proving the first assertion.

Given a weak operator neighborhood of zero, start with \(T_1=I\).
Having chosen \(T_1,\ldots,T_k\), take \(T_{k+1}=g_\alpha\)
so far along the net that both \(T_i^{-1}g_\alpha\) and
\(g_\alpha^{-1}T_i\) lie in that neighborhood for every \(i\le k\).
Direct the neighborhoods by reverse inclusion.
\end{proof}

\subsection{The norm of a sum of isometric copies}

Let \(\V_N\) consist of all pointwise limits on \(Z^N\) of the form
\begin{equation}\label{eq:nu}
     \nu(w_1,\ldots,w_N)
       =\lim_\alpha\Big\|\sum_{i=1}^N T_{i,\alpha}w_i\Big\|
\end{equation}
with~\eqref{eq:separation}. The nets of Lemma~\ref{lem:two}
admit such a subnet by compactness of the product of the intervals
\([0,\sum_i\|w_i\|]\) over \(w\in Z^N\).

\begin{proposition}\label{prop:exact}
For every \(n\ge1\) and \(\nu\in\V_n\),
\begin{equation}\label{eq:exact}
           \nu(w_1,\ldots,w_n)^2=\sum_{i=1}^n\|w_i\|^2
                         \qquad(w_1,\ldots,w_n\in Z).
\end{equation}
\end{proposition}

We first determine \(\nu(e,\ldots,e)\). Deleting terms lets us
use real signs in the type and cotype inequalities. Grouping
terms realizes arbitrary integer powers of this value.

\begin{lemma}\label{lem:suppression}
Each \(\nu\in\V_N\) is a norm for which deleting any set of
coordinates is contractive. Moreover, \((Z^N,\nu)\) is finitely
representable in \(Z\), and its finite-dimensional subspaces
satisfy \(\PP_\delta(r_\delta)\) for each \(\delta>0\).
\end{lemma}

\begin{proof}
The limit is a seminorm. Fix \(i\) and apply \(T_{i,\alpha}^{-1}\)
to the sum. The contribution from the other coordinates,
\(z_\alpha=\sum_{j\ne i}T_{i,\alpha}^{-1}T_{j,\alpha}w_j\),
is weakly null by~\eqref{eq:separation}. For every \(\delta>0\),
choose an admissible subspace for \(w_i\) of finite codimension.
The distance from \(z_\alpha\) to this subspace tends to zero.
Apply~\eqref{eq:transfer}, take the limits in~\eqref{eq:nu} and
let \(\delta\downarrow0\) to obtain
\[
       \nu(w_1,\ldots,w_{i-1},0,w_{i+1},\ldots,w_N)
        =\lim_\alpha\|z_\alpha\|
        \le\lim_\alpha\|z_\alpha+w_i\|=\nu(w).
\]
Repeated deletion yields
\(\max_i\|w_i\|\le\nu(w)\le\sum_i\|w_i\|\).
Thus the maps \(w\mapsto\sum_i T_{i,\alpha}w_i\) have norm at
most \(N\). On the unit sphere of any finite-dimensional subspace
the convergence in~\eqref{eq:nu} is uniform by a finite net argument.
This gives finite representability, and Lemma~\ref{lem:limit}
transfers the codimension bound.
\end{proof}

\begin{lemma}\label{lem:group}
Let \(\nu\in\V_n\), \(x_i\in S_Z\), \(k_i\ge1\) and
\(\mu_i\in\V_{k_i}\) for \(1\le i\le n\). Put
\(s_i=\mu_i(e,\ldots,e)\) and \(K=\sum_i k_i\).
There is a norm \(\sigma\in\V_K\) with
\begin{equation}\label{eq:group}
             \sigma(e,\ldots,e)=\nu(s_1x_1,\ldots,s_nx_n).
\end{equation}
\end{lemma}

\begin{proof}
Take \(T_{i,\alpha}\) realizing \(\nu\) and \(S_{ij,\lambda}\),
\(1\le j\le k_i\), realizing \(\mu_i\), using a common product
index for the inner nets. Set \(w_{i,\lambda}=\sum_j S_{ij,\lambda}e\).
Since \(\|w_{i,\lambda}\|\to s_i\ge1\), almost transitivity
gives \(V_{i,\lambda}\in G\) with
\(V_{i,\lambda}w_{i,\lambda}\to s_i x_i\), adjoining a positive
error parameter tending to zero to the index \(\lambda\) if needed.
Put
\[
               R_{ij}=T_{i,\alpha}V_{i,\lambda}S_{ij,\lambda}.
\]
Using ultrafilters containing the tails, take ultralimits
first in \(\alpha\), then in \(\lambda\).
For \(i\ne i'\) the only factor in \(R_{ij}^{-1}R_{i'j'}\)
varying with \(\alpha\) is the middle factor
\(T_{i,\alpha}^{-1}T_{i',\alpha}\), which tends to zero in
\(\mathrm{WOT}\) for fixed \(\lambda\). Within a group,
\(R_{ij}^{-1}R_{ij'}=S_{ij,\lambda}^{-1}S_{ij',\lambda}\)
tends to zero in \(\mathrm{WOT}\) for \(j\ne j'\).
The product ultrafilter realizes these separation limits and,
for every \(v\in Z^K\), the iterated limit of the bounded scalars
\(\|\sum_{i,j} R_{ij}v_{ij}\|\). Directing its sets by reverse inclusion and
choosing a pair of indices in each set therefore gives a net
as in~\eqref{eq:nu} defining a member of \(\V_K\).
Its value at \((e,\ldots,e)\) is the limit in \(\lambda\) of
\(\nu(V_{1,\lambda}w_{1,\lambda},\ldots,V_{n,\lambda}w_{n,\lambda})\),
giving~\eqref{eq:group}.
\end{proof}

\begin{proof}[Proof of Proposition~\ref{prop:exact}]
For \(\sigma\in\V_N\) let \(u_i\) have entry \(e\) in position \(i\)
and zero elsewhere. Each sign change is a difference of two
coordinate projections and has norm at most two by
Lemma~\ref{lem:suppression}. The type and cotype inequalities of
\(Z\) pass to \((Z^N,\sigma)\) by finite representability. Hence
for \(1<s<2<q<\infty\),
\[
 \frac{N^{1/q}}{2C_q}\le\frac{S((u_i))}{2}
    \le\sigma(e,\ldots,e)\le2S((u_i))\le2T_sN^{1/s}.
\]
Fix \(a=\nu(e,\ldots,e)\). Starting with \(\nu\), suppose a norm
in \(\V_{n^j}\) takes the value \(a^j\) on the constant tuple.
Use it for each of the \(n\) inner groups in Lemma~\ref{lem:group}
with outer norm \(\nu\) and \(x_i=e\). The resulting value is
\(\nu(a^je,\ldots,a^je)=a^{j+1}\). Thus for every \(j\ge1\)
the preceding estimates with \(N=n^j\) give
\[
     (2C_q)^{-1/j}n^{1/q}\le a\le(2T_s)^{1/j}n^{1/s}.
\]
Let \(j\to\infty\) for fixed \(s,q\), then let \(s,q\to2\).
This gives \(a=\sqrt n\).

Now use~\eqref{eq:group} with arbitrary positive integers \(k_i\).
The identity just proved for the inner groups and for the full
tuple yields
\[
         \nu(\sqrt{k_1}x_1,\ldots,\sqrt{k_n}x_n)^2=\sum_i k_i .
\]
Homogeneity extends this to positive rational \(k_i\) by clearing
denominators, and continuity to nonnegative real \(k_i\). Taking
\(k_i=\|w_i\|^2\) and \(x_i=w_i/\|w_i\|\) when \(w_i\ne0\)
proves~\eqref{eq:exact}.
\end{proof}

\subsection{The mean of three points}

The sum formula lets us repeat a finite-dimensional section in an
\(\ell_2\)-sum with the same codimension bound. A fixed decrease
in the second moment would force this bound to grow with the
number of copies by Lemma~\ref{lem:matrix}.

\begin{proof}[Proof of Proposition~\ref{cor:one}]
In a Hilbert space take \(Y=e^\perp\). Conversely, assume
\(r_X(e,\delta)<\infty\) for some \(e\) and every \(\delta>0\).
Take \(Z=X^\U\) as above. For
\(a,b,c\in S_X\) and \(u\in X\), put \(m=(a+b+c)/3\), \(z=m-u\),
and let \(\xi\) take the values \(a-m,b-m,c-m\) with equal weights.
Write \(D=\max\{\|a-m\|,\|b-m\|,\|c-m\|\}\).
For \(V=\operatorname{span}\{a,b,c,u\}\) in the diagonal copy
of \(X\), Lemma~\ref{lem:suppression} and
Proposition~\ref{prop:exact} give \(\PP_\delta(r_\delta)\) on
\(\ell_2^N(V)\) for every \(N\). If \(D>0\) and \(z\ne0\),
Lemma~\ref{lem:matrix} applied to \(\xi/D,z/D\) gives
\[
       \E\|\xi\|^2-(1+\delta)^2\E\|\xi+z\|^2
                                       \le d_{\F}D^2 r_\delta/N.
\]
The same bound is immediate if \(D=0\) or \(z=0\).
Let \(N\to\infty\) and then \(\delta\downarrow0\). Thus
\(\|a-u\|^2+\|b-u\|^2+\|c-u\|^2\) is minimized at \(u=m\).
Apply Chelidze's criterion with three equal positive weights
\cite[p.~232, Theorem, \textup{(iii)}\(\Rightarrow\)\textup{(i)}]{chelidze}
to \(X_{\R}\). The resulting parallelogram identity gives an
inner product over \(\F\) by polarization.
\end{proof}

\begin{proof}[Proof of Theorem~\ref{thm:hilbert}]
If \(X\) is Hilbert, \(V\cap e^\perp\) is admissible of codimension
one in each section \(V\) through \(e\), and \(V\) itself cannot
be admissible. Conversely, Lemma~\ref{lem:direction} gives
\(\RR_n(X,\delta)=R_n(e,\delta)\) even for \(e=e(n,\delta)\).
Theorem~\ref{thm:global} yields \(\PP_\delta(r_\delta)\) at every
tolerance, so Proposition~\ref{cor:one} applies. If \(X\) is
non-Hilbert, the same proposition rules out these uniform bounds.
The logarithmic limit and the stated linear bounds now follow
from Theorem~\ref{thm:global} and Lemma~\ref{lem:direction}, with
the same tolerance in every direction.
\end{proof}

\section{Finite partitions and nonlinear rigidity}\label{sec:nonlinear}

To prove Theorem~\ref{thm:finite-domain}, we compare differences of
points in the same part of a finite partition. We first explain
how a subspace of finite codimension and a map with relatively
compact range can each give rise to such a partition.

\subsection{Partitions obtained from a subspace or a map}

We say that a unit vector \(e\) satisfies the \emph{partition
condition} if, for every \(\eps>0\), there is a finite partition
of \(B_X\) such that
\begin{equation}\label{eq:part-test}
       \|u-v\|\le\|u-v+te\|+\eps \qquad(t\in\F)
\end{equation}
whenever \(u,v\) belong to the same part. We identify partitions
with colorings. No measurability of the parts is required.

Suppose first that \(r_X(e,\eta)<\infty\) for every \(\eta>0\).
Choose a finite-codimensional subspace \(Y\) admissible for
\((e,\eta)\) and partition \(B_X\)
according to a finite cover of its image in \(X/Y\) by sets of
diameter at most \(\eta\). A difference \(w=u-v\) within one part is
within \(2\eta\) of some \(y\in Y\). By~\eqref{eq:one}, for every \(t\in\F\),
\[
  \|w\|-\|w+te\|\le4\eta+\frac{\eta}{1+\eta}\|y\|\le6\eta ,
\]
since \(\|y\|\le2+2\eta\). Take \(\eta=\eps/6\).

A map \(F\) is \emph{nonexpansive} if \(\Lip(F)\le1\).
A map \(A:\Omega\to X\) is \emph{accretive} if
\[
        \|u-v+t(Au-Av)\|\ge\|u-v\|
                      \qquad(u,v\in\Omega,\ t>0,\ t\in\R).
\]
The displacement \(A=J_Z-F\) of a nonexpansive map is accretive,
since the left hand side is at least
\((1+t)\|u-v\|-t\|F(u)-F(v)\|\).

For an accretive map we take the direction of a nonzero increment.
It suffices to prove~\eqref{eq:part-test} for real \(t\), even
over \(\C\). Indeed, color \(w\)
by the parts containing \(\lambda w\) in a real-parameter partition
of error \(\eps/2\) for all \(\lambda\) in an \(\eps/4\)-net of the
unit circle. For a same-color difference \(z\) and \(t\ne0\), choose
\(\lambda\) within \(\eps/4\) of \(\bar t/|t|\). Then
\(\|z\|\le\|\lambda z+|t|e\|+\eps/2\le\|z+te\|+\eps\)
since \(\|z\|\le2\).

\begin{proposition}
\label{prop:increment-partition}
Let \(A:\Omega\to X\) be continuous, locally compact and accretive
on an open subset of a Banach space over \(\F\).
For each segment \([a,b]\subset\Omega\) with \(Aa\ne Ab\), the
direction \(e=(Aa-Ab)/\|Aa-Ab\|\) satisfies the partition
condition~\eqref{eq:part-test}. No transitivity assumption is needed.
\end{proposition}

\begin{proof}
We compare translated endpoints on successive subintervals of
\([a,b]\). To sum the estimates we need one norming functional
valid on all subintervals. For increments we use the real dual
of \(X_{\R}\) throughout this section.

For \(p,q\in\Omega\), \(p\ne q\), \emph{every} norming functional
\(f\) of \(p-q\) satisfies \(f(Ap-Aq)\ge0\). Indeed, put
\(z=Ap-Aq\) and \(p_t=p-tz\). For small \(t>0\), accretivity gives
\[
 \|p-q\|-tf(z)\le\|p_t-q\|\le\|p_t-q+t(Ap_t-Aq)\|
 \le\|p-q\|+t\|Ap_t-Ap\|.
\]
Divide by \(t\) after subtraction and use continuity.

Fix \(\eta>0\), set \(D=\|a-b\|\), \(u=(a-b)/D\),
\(H=\|Aa-Ab\|\), \(a_j=b+j(a-b)/m\) and \(r=D/(m\eta)\).
For large \(m\), every \(a_j+rB_X\) lies in \(\Omega\) and has
relatively compact image by a finite cover of \([a,b]\).
By continuity at the endpoints we can also ensure
\[
 \|A(a+rw)-Aa\|+\|A(b+rw)-Ab\|<\eta H/2\qquad(w\in B_X).
\]
Color \(w\in B_X\) by the parts containing \(A(a_j+rw)\) in
finite partitions of those images of mesh at most \(\eta H/(2m)\),
simultaneously for \(0\le j\le m\).

For a same-colored difference \(h=w-w'\), put \(k=h+\eta u\).
If \(k\ne0\), let \(f\) norm \(k\). Since
\((a_j+rw)-(a_{j-1}+rw')=rk\) for each \(j\), the sign
inequality for \(f\) gives
\[
 f\big(A(a_j+rw)-A(a_{j-1}+rw)\big)\ge-\eta H/(2m)
\]
after replacing \(w'\) by \(w\) at the lower endpoint. Summing
and using the endpoint bound gives \(f(e)\ge-\eta\). Thus for
\(0\le t\le4\),
\[
 \|h+te\|\ge\|k\|+tf(e)-\eta\ge\|h\|-6\eta .
\]
This also holds if \(k=0\), since then \(\|h\|=\eta\).
For \(t>4\) use \(\|h\|\le2\), and for \(t<0\) interchange
\(w,w'\). Since \(\eta>0\) was arbitrary, this proves the assertion
for real parameters and hence, by the preceding argument, over \(\F\).
\end{proof}

\subsection{A shorter translate in every finite coloring}

A vector shortened by a translation need not be a difference
of points of the same color. We approximate one of many such
vectors by a difference, with the error given by an average
of the others. For Section~\ref{sec:examples} we allow vectors
of different lengths.

\begin{lemma}\label{lem:ramsey}
Fix \(B>0\), \(\eps>0\) and an integer \(M\ge2\). Set
\(R=(M+1)B/2\). For each finite coloring of \(RB_X\) there is
an \(N\ge M+1\) with the following property. Given
\(y_1,\ldots,y_N\) of norm at most \(B\) such that every average
over \(M\) distinct indices has norm at most \(\eps\), there are
same-colored \(w,w'\in RB_X\) and \(i_1<\cdots<i_{M+1}\) with
\[
 h=w-w'=y_{i_1}-\frac1M\sum_{j=2}^{M+1}y_{i_j},
 \qquad \|h-y_{i_1}\|\le\eps .
\]
\end{lemma}

\begin{proof}
Choose \(N\) by the finite Ramsey theorem~\cite{ramsey} for the
given number of colors and a homogeneous set of size \(M+1\).
Give each increasing \(M\)-tuple the color of
\[
        \sum_{j=1}^M\frac{M+1-j}{M}\,y_{i_j}\in RB_X .
\]
On a homogeneous set, take \(w\) from the first \(M\) indices and
\(w'\) from the last \(M\). Subtraction gives the formula.
\end{proof}

\begin{proposition}\label{prop:colours}
Let \(X\) be an infinite-dimensional Banach space over \(\F\).
Suppose there are \(\rho,\tau>0\) and an integer \(M\ge2\) such
that for each \(x\in S_X\) and each \(N\ge M\) there are
\(y_1,\ldots,y_N\in S_X\) satisfying
\begin{equation}\label{eq:samples}
 \|y_i+\tau x\|\le1-\rho\tau,\qquad
 \left\|M^{-1}\sum_{i\in J}y_i\right\|\le\rho\tau/8
       \quad(J\subset\{1,\ldots,N\},\ |J|=M).
\end{equation}
Put \(R=(M+1)/2\) and \(d=3\rho\tau/4\). For every \(x\in S_X\)
and every finite coloring of \(RB_X\), two points \(w,v\) of the
same color satisfy
\begin{equation}\label{eq:colour-drop}
            \|w-v\|-\|w-v+\tau x\|\ge d,\qquad \|w-v\|\le 2.
\end{equation}
\end{proposition}

\begin{proof}
Apply Lemma~\ref{lem:ramsey} with \(B=1\) and \(\eps=\rho\tau/8\),
then choose the vectors in~\eqref{eq:samples} for the resulting \(N\).
Write \(v=w'\). Since \(w-v\) is within \(\eps\) of \(y_{i_1}\),
its norm is at most \(1+\eps\le2\), and translation by \(\tau x\)
decreases that norm by at least \(\rho\tau-2\eps=d\).
\end{proof}

Under this hypothesis the partition condition fails in every
direction. Indeed, color \(w\in RB_X\) by the part containing \(w/R\).
Dividing~\eqref{eq:colour-drop} by \(R\) contradicts~\eqref{eq:part-test}
for \(\eps<d/R\).
By Proposition~\ref{prop:increment-partition}, a continuous locally
compact accretive map on a connected open subset of \(X\) must
therefore be constant on each segment in its domain, hence on
the whole domain.

We now construct the vectors in~\eqref{eq:samples}. To control
their averages we use type in the superreflexive case and
finite sums of the hexagonal plane otherwise.

\begin{lemma}\label{lem:samples}
Suppose that \(X\) has an asymptotically transitive norm and is
not a Hilbert space. There are
\(0<\rho,\tau\le1\) and an integer \(M\ge2\) with the following
property. For every \(x\in S_X\) and \(N\ge M\) there are
\(y_1,\ldots,y_N\in S_X\) satisfying~\eqref{eq:samples}.
If \(X\) is not superreflexive, the three constants are absolute.
\end{lemma}

\begin{proof}
Since~\eqref{eq:samples} uses only real coefficients, we replace
\(X\) by \(X_{\R}\) throughout this proof. By
Propositions~\ref{cor:one} and~\ref{prop:exactrank} and
Lemma~\ref{lem:direction}, some \(\delta>0\) satisfies
\(r_X(x,\delta)=\infty\) for every \(x\in S_X\).
Put \(\tau=1-(1+\delta)^{-1}\) and \(\rho=\tau/2\).
Fix \(x\in S_X\). For each real subspace \(Y\) of finite codimension normalize a
vector in \(Y\) violating~\eqref{eq:one} in direction \(x\), changing its sign if needed, to obtain
\(y_Y\in S_Y\) and \(s>0\) with \(\|y_Y+sx\|<1-\tau\).
Then \(\tau<s<2\) and by convexity \(\|y_Y+tx\|\le1-\rho t\)
for \(0\le t\le\tau\). Ordered by reverse inclusion,
\(y_Y\rightharpoonup0\), since eventually \(Y\subset\ker f\)
for each \(f\in X^*\). Thus the net violates the non-strict analogue
of Opial's sequential condition (cf.~\cite{opial}).

Suppose first that \(X\) is superreflexive. Then \(p_X>1\), since
otherwise \(\ell_1\) would be finitely representable in \(X\)
by Maurey--Pisier~\cite[Theorem~2.3]{mp}. Choose \(1<p<p_X\) and \(M\ge2\)
with \(4T_p M^{1/p-1}\le\rho\tau/8\). For each \(N\ge M\), apply
Lemma~\ref{lem:weakselect} with \(B=1\) and \(s=p\).
The indicator bound in~\eqref{eq:weakbound} gives the second
inequality in~\eqref{eq:samples}.

If \(X\) is not superreflexive we choose \(\rho,\tau\) afresh
to obtain absolute constants. Take \(p,H\) from
Proposition~\ref{prop:hexagon} on \(X\). We construct a
centered variable \(\xi\) in \(B_H\) and \(z\in B_H\) with
\[
 a=\|\xi\|_{L^p(H)},\quad b=\|\xi+z\|_{L^p(H)},\qquad
 a-b\ge\kappa,\qquad
 \Big\|M^{-1}\sum_{i=1}^M\xi_i\Big\|_{L^p(H)}\le C/\sqrt M
\]
for independent copies, with \(\kappa=1/64\) and absolute \(C<\infty\).
For \(1\le p\le4\) use the three points in
Theorem~\ref{thm:absolute}. Since \(a,b\le1\), we have
\(a-b\ge(a^p-b^p)/4\ge1/64\). The average estimate follows by expanding
the fourth moment of each of the two scalar coordinate sums.
Centering leaves only fourth powers and products of two squares,
whose total is at most \(3M^2\) for each coordinate.

For \(p\ge4\), take a Bernoulli variable \(B\) of parameter
\(q=e^{-p/2}\) on a line and put \(\xi=B-q,\ z=q-1/2\). Now
\(b=1/2\) and \(a\ge e^{-1/2}(1-e^{-2})>1/2+1/64\),
using \(e^{-1/2}>3/5\) and \(e^{-2}<7/50\).
If \(|t|\le p/4\), then
\[
 \log\E e^{t\xi}\le q(e^t-1-t)\le e^{-p/4}t^2/2\le 4t^2/p .
\]
For \(|t|>p/4\) use \(\log\E e^{t\xi}\le |t|\le4t^2/p\).
For \(W=M^{-1}\sum_{i=1}^M\xi_i\), independence gives
\[
   \E e^{p\sqrt M |W|}
       \le \E e^{p\sqrt M W}+\E e^{-p\sqrt M W}\le 2e^{4p}.
\]
Applying \(s^p\le e^{p(s-1)}\) to \(s=\sqrt M|W|\) gives
\(\|W\|_p\le 2^{1/p}e^3/\sqrt M\).

Take \(N\) independent copies of \(\xi\) on a finite probability space.
The resulting \(L^p(H)\) is a finite \(\ell_p\)-sum of copies of
\(H\) by rescaling each atom. Its unit vectors \(\xi_i/a\) shorten
by at least \(\kappa\) upon translation by the constant \(z/a\).
The translation length lies in \([\kappa,2]\). By convexity, at
the common length \(\tau=\kappa/2\) the drop is at least
\(\kappa\tau/2\). Take \(\rho=\kappa/4\), then fix \(M\) with
\(C/(\kappa\sqrt M)<\rho\tau/16\). Embed this finite sum almost
isometrically into \(X\). Use asymptotic transitivity and rescaling
to send the unit vector in the constant direction to \(x\) while
keeping both norm bounds arbitrarily close to one. Normalizing the
images of the \(\xi_i/a\) changes each vector by an arbitrarily
small amount, so both strict margins give~\eqref{eq:samples}.
\end{proof}

\subsection{Perturbations of finite-codimensional inclusions}

Let \(Z\subset X\) be closed and of finite codimension. For an accretive map
on a relatively open subset of \(Z\), the point \(p-t(Ap-Aq)\)
used in Proposition~\ref{prop:increment-partition} may lie outside
\(Z\). For a Lipschitz map we can compare distances directly.
We translate the segment inside \(Z\) and partition a bounded
set in a complement to obtain a coloring of \(RB_X\).

\begin{lemma}\label{lem:tel}
Let \(\Omega\subset Z\) be nonempty, relatively open and convex.
Let \(F=J_Z+K\), where \(K:\Omega\to X\) is locally compact and
Lipschitz. Put \(L=\Lip(F)\) and, for distinct \(a,b\in\Omega\), write
\begin{equation}\label{eq:uv}
 D=\|a-b\|,\qquad u=(a-b)/D,\qquad v=(F(a)-F(b))/D .
\end{equation}
For every \(R>0\) and \(\eta>0\) there is a finite coloring of
\(RB_X\) such that whenever \(w,w'\) have the same color,
\(h=w-w'\) satisfies
\begin{equation}\label{eq:tel-eq}
                 \|v+h\|\le L\|u+h\|+\eta .
\end{equation}
\end{lemma}

\begin{proof}
There is a bounded projection \(P:X\to Z\). Indeed, choose a
linear right inverse of the quotient map onto the finite-dimensional
space \(X/Z\) and let \(Q\) be its composition with the quotient
map, so that \(P=I-Q\). Put \(R_0=R\|P\|\).
Write \(r=D/m\), \(a_j=b+jru\) for \(0\le j\le m\).
For large \(m\), all \(a_j+rR_0 B_Z\) lie in \(\Omega\) and have
relatively compact \(K\)-images. Indeed, cover \([a,b]\) by
finitely many relative balls whose doubles have these properties
and take \(rR_0\) smaller than every radius in the cover.

For each \(j\), partition the image into finitely many sets of
diameter at most \(r/m\). Color \(w\in RB_X\) by the list of parts
containing \(K(a_j+rPw)\) for \(0\le j\le m\). Add to the color
the part containing \(Qw\) in a finite partition of \(Q(RB_X)\)
of mesh at most \(\eta/[2(1+L)]\), possible since \(Q\) has
finite rank. For \(w,w'\) of the same color write \(h=w-w'\).
Comparing \(a_j+rPw\) with \(a_{j-1}+rPw'\) and replacing the
lower \(K\)-value by \(K(a_{j-1}+rPw)\) gives
\[
 \|F(a_j+rPw)-F(a_{j-1}+rPw)+rPh\|
   \le Lr\|u+Ph\|+r/m .
\]
Sum over \(j\) by the triangle inequality, divide by \(D=mr\),
and return the two endpoints to \(a,b\). Thus
\[
 \|v+Ph\|\le L\|u+Ph\|+(1+2LR_0)/m.
\]
Choose \(m\) so large that the last term is at most \(\eta/2\).
Replacing \(Ph\) by \(h\) costs at most
\((1+L)\|Qh\|\le\eta/2\), proving~\eqref{eq:tel-eq}.
Only the subdivision and the coloring depend on the projection.
\end{proof}

We choose a scale \(s\) at which the decrease in norm persists
after adding \(su\) to the difference. The following estimate
will also be used for linear operators in Section~\ref{sec:operators}.

\begin{lemma}\label{lem:drop-bound}
Let \(u,e\in S_X\), \(d,\tau,t>0\), \(s=d/4\), \(v=u+te\) and
\(L,E\ge0\). If \(h\in X\) satisfies
\[
 \|h\|\le2,\qquad \|h-\tau e\|\le\|h\|-d,\qquad
 \|h+sv\|\le L\|h+su\|+E,
\]
then \((2+s)(L-1)_++E\ge std/(2\tau)\).
\end{lemma}

\begin{proof}
For \(k=h+su\) we have \(\|k\|\le2+s\) and
\(\|k\|-\|k-\tau e\|\ge d-2s=d/2\), so \(k\ne0\).
Any real norming functional \(f\) of \(k\) satisfies
\(\tau f(e)\ge\|k\|-\|k-\tau e\|\ge d/2\). Consequently
\[
 L\|k\|+E\ge\|k+ste\|\ge\|k\|+std/(2\tau).
\]
Use \((L-1)\|k\|\le(2+s)(L-1)_+\).
\end{proof}

\begin{proof}[Proof of Theorem~\ref{thm:finite-domain}]
By Lemma~\ref{lem:samples} and Proposition~\ref{prop:colours}
fix \(R,d,\tau>0\) for~\eqref{eq:colour-drop}. Put
\[
 s=d/4,\qquad c_X=\frac{d^2}{8\tau(2+d/4)} .
\]
For \(F=J_Z+K\) write \(L=\Lip(F)\). If \(K\) is constant,
\(L=1\). Otherwise take \(a,b\) with \(K(a)\ne K(b)\), use
\eqref{eq:uv}, and set
\[
     t=\|v-u\|=\frac{\|K(a)-K(b)\|}{\|a-b\|},
                 \qquad e=(v-u)/t .
\]
Apply Lemma~\ref{lem:tel} with radius \(R/s\) and
error \(\eta>0\). Color each \(w\in RB_X\) by the color of \(w/s\).
By~\eqref{eq:colour-drop} in direction \(-e\) there is a same-colored
difference \(h\) satisfying the first two bounds of
Lemma~\ref{lem:drop-bound}. Multiplying~\eqref{eq:tel-eq} for \(h/s\)
by \(s\) gives the third with \(E=s\eta\). Hence
\[
 (2+s)(L-1)_++s\eta\ge std/(2\tau).
\]
Let \(\eta\downarrow0\). Since \(t>0\), this forces \(L>1\).
Taking the supremum over pairs gives~\eqref{eq:lead}.
In the non-superreflexive case the proof of Lemma~\ref{lem:samples}
gives \(\tau=2^{-7}\) and \(\rho=2^{-8}\). Hence \(d=3\cdot2^{-17}\) and
\(c_X=9/[2^{11}(2^{20}+3)]>2^{-28}\).
\end{proof}

Under the hypotheses of Theorem~\ref{thm:finite-domain}, taking
\(\Omega=Z\) gives \(\|J_Z+K\|\ge1+c_X\|K\|\) for every compact
linear \(K:Z\to X\). On a connected relatively open subset of \(Z\),
a nonexpansive map with locally compact displacement is a translation,
since the theorem makes its displacement constant on each relative ball.

\subsection{Projections and Hilbert space characterizations}

Can projections onto proper subspaces of finite codimension have
norms tending to one if we allow both the domain and the range
to vary?

\begin{corollary}\label{cor:hyperplanes}
An asymptotically transitive \(X\) is a Hilbert space if and only
if for every \(\eps>0\) there are a finite-codimensional \(Z\subset X\)
and a linear projection of \(Z\) onto a hyperplane of \(Z\) of norm
at most \(1+\eps\). The same criterion holds with a proper
finite-codimensional subspace of \(Z\) in place of the hyperplane.
\end{corollary}

\begin{proof}
Orthogonal projections suffice in a Hilbert space. Otherwise, for
any such projection \(P\), the finite-rank map \(T=J_Z(P-I_Z)\)
has norm at least one by testing a unit vector of \(\ker P\).
Theorem~\ref{thm:finite-domain} with \(\Omega=Z\) gives
\(\|P\|=\|J_Z+T\|\ge1+c_X\), uniformly over all \(Z\) and \(P\).
\end{proof}

Taking \(Z=X\) answers~\cite[Problem~5.5]{cfr}.

For \(e\in S_X\) and a finite-codimensional \(Y\) with \(e\notin Y\),
the least factor in~\eqref{eq:one} is the norm of the projection
of \(Y+\F e\) onto \(Y\) along \(e\). For an arbitrary \(X\) put
\[
 \kappa_\infty(e)=\inf_{\codim Y<\infty}
                   \sup_{y\in Y}\frac{\|y\|}{\|y+e\|},
\]
where a zero denominator gives \(+\infty\). The supremum is at least
one by taking large multiples of a nonzero vector. On the kernel of
an \(\F\)-linear norming functional for \(e\) we have \(\|y+e\|\ge1\), so
\(\kappa_\infty(e)\le2\). By homogeneity, a bound \(C\ge1\) on the
quotient on \(Y\) is equivalent to
\(\|y\|\le C\|y+te\|\) for all \(y\in Y\) and \(t\in\F\).
Its infimum is unchanged on realification by
Lemma~\ref{lem:comparison}.
Proposition~\ref{prop:exactrank} and Lemma~\ref{lem:direction}
show that \(\kappa_\infty(e)\) is independent of \(e\) under
asymptotic transitivity. Its common value \(\kappa_\infty(X)\)
is one precisely in Hilbert spaces by Proposition~\ref{cor:one}.

Condition \textup{(ii)} below says that \(\kappa_\infty(e)=1\)
for at least one direction \(e\). The partition condition links
this geometric property to the conditions on accretive and
nonexpansive maps in \textup{(iv)}--\textup{(vi)}.

\begin{theorem}\label{thm:six}
Suppose \(X\) has an asymptotically transitive norm. The following
conditions are equivalent.
\begin{itemize}
\item[\rm (i)] \(X\) is a Hilbert space.
\item[\rm (ii)] For some \(e\in S_X\) and every \(\eps>0\) there
is a closed subspace \(Y\) of finite codimension such that
\[
                \|y\|\le(1+\eps)\|y+te\|
                     \qquad(y\in Y,\ t\in\F).
\]
\item[\rm (iii)] For some \(e\in S_X\) and every \(\eps>0\) there
is a finite partition of \(B_X\) such that
\[
       \|u-v\|\le\|u-v+te\|+\eps\qquad(t\in\F)
\]
whenever \(u,v\) belong to the same part.
\item[\rm (iv)] On some nonempty open ball in \(X\) there exists a
nonconstant continuous accretive map into \(X\) with relatively
compact range.
\item[\rm (v)] On some nonempty open ball in \(X\) there exists a
nonexpansive map \(F\) into \(X\) for which \(I-F\) is nonconstant
and has relatively compact range.
\item[\rm (vi)] There exist a closed finite-codimensional subspace
\(Z\) of \(X\), a nonempty relatively open ball \(B\) in \(Z\)
and a nonexpansive mapping \(F:B\to X\) such that \(J_Z-F\)
is nonconstant and has relatively compact range.
\end{itemize}
\end{theorem}

\begin{proof}
Proposition~\ref{cor:one} gives the equivalence of \textup{(i)}
and \textup{(ii)}. The quotient partition gives
\textup{(ii)}\(\Rightarrow\)\textup{(iii)}, and
Proposition~\ref{prop:increment-partition} gives
\textup{(iv)}\(\Rightarrow\)\textup{(iii)}. If \(X\) is non-Hilbert,
Lemma~\ref{lem:samples} gives the hypotheses of
Proposition~\ref{prop:colours}, ruling out \textup{(iii)} by
rescaling and hence also \textup{(iv)}.

If \(X\) is Hilbert, let \(Q\) be the orthogonal projection onto
a line. On the open unit ball \(F=I-Q\) is nonexpansive and
\(I-F=Q\) is nonconstant with relatively compact range. This proves
\textup{(i)}\(\Rightarrow\)\textup{(v)}. Taking \(A=I-F\) gives
\textup{(v)}\(\Rightarrow\)\textup{(iv)} by accretivity of the
displacement, and taking \(Z=X\) gives
\textup{(v)}\(\Rightarrow\)\textup{(vi)}. Finally, if \(X\) is
non-Hilbert, Theorem~\ref{thm:finite-domain} makes \(J_Z-F\)
constant on the ball in \textup{(vi)}, a contradiction.
\end{proof}

In Section~\ref{sec:examples} we ask whether \(\kappa_\infty(e)\)
is the least Lipschitz constant of a map that identifies two points
in direction \(e\) and has locally compact displacement.

\section{Prescribed increments and sharp bounds in Bochner spaces}\label{sec:examples}

We prove Theorem~\ref{thm:secant} by testing the increment
\(F(a)-F(b)\) against centered distributions. The argument has
two parts. On any Banach space, a supporting functional yields
an operator \(A\) with \(Au=v\), \(\rank(A-I)\le 1\) and
\(\|A\|\le B_p(u,v)\). For the reverse bound on a Bochner space,
we realize independent samples on each cell of a common partition.

Fix \(1\le p<\infty\) and a nonzero Banach space \(E\) over \(\F\).
In results on \(X=L^p([0,1];E)\) take \(Z\subset X\) closed and of
finite codimension and \(\Omega\subset Z\) nonempty, relatively
open and convex, unless otherwise stated.

For any Banach space \(X\), write \(\|\xi\|_{p,X}=(\E\|\xi\|^p)^{1/p}\).
For \(u\in S_X\) and \(v\in X\), formula~\eqref{eq:Buv} becomes
\[
 B_p(u,v)=\sup_{\E\xi=0}\frac{\|v+\xi\|_{p,X}}{\|u+\xi\|_{p,X}}.
\]
The supremum is over finitely supported \(X\)-valued random
variables. Equivalently one can allow all centered Bochner
\(L^p\) laws, by simple approximation followed by subtraction
of the mean. Jensen's inequality gives
\(\|u+\xi\|_{p,X}\ge1\), so \(B_p(u,v)\le1+\|v-u\|\).
Taking the uniform law on \(\{nu,-nu\}\) and letting \(n\to\infty\)
gives \(B_p(u,v)\ge1\).

\subsection{Proof of the two-point formula}

We start with the linear construction. A single real supporting
functional will suffice even for a complex-linear perturbation.

\begin{lemma}\label{lem:support}
Let \(X\) be a real Banach space, \(g:X\to\R\) continuous and \(x_0\in X\).
If \(\E g(W)\le0\) for every finitely supported random variable
\(W\) with mean \(x_0\), there is an \(f\in X^*\) such that
\(g(x)\le f(x-x_0)\) for every \(x\in X\).
\end{lemma}

\begin{proof}
Set \(H(x)=\sup_{\E W=x}\E g(W)\) over finite laws. Mixing
a law of mean \(x\) with the constant \(2x_0-x\) in equal
proportions gives \(g(x)\le H(x)\le-g(2x_0-x)\).
Mixing laws also proves concavity. Thus \(H\) is finite and
locally bounded, hence continuous. A supporting hyperplane at
\(x_0\) gives \(H(x)\le H(x_0)+f(x-x_0)\) by Hahn--Banach.
Now use \(H(x_0)\le0\).
\end{proof}

\begin{lemma}\label{lem:rankone}
For every Banach space \(X\) over \(\F\), \(u\in S_X\) and \(v\in X\)
there is an \(A\in\B(X)\) such that
\[
       Au=v,\qquad \rank_{\F}(A-I)\le1,\qquad \|A\|\le B_p(u,v).
\]
If \(v=0\), then \(A\) is a projection with kernel \(\F u\).
\end{lemma}

\begin{proof}
For \(u=v\) take \(A=I\). Otherwise put \(B=B_p(u,v)\) and apply
Lemma~\ref{lem:support} on the underlying real space at zero to
\(g(h)=\|h+v\|^p-B^p\|h+u\|^p\). The resulting real functional
satisfies \(f(-u)\ge\|v-u\|^p>0\). Put \(\varphi=f\) over \(\R\)
and \(\varphi(x)=f(x)-if(ix)\) over \(\C\). Then
\(\varphi\) is \(\F\)-linear, since in the complex case
\(\varphi(ix)=i\varphi(x)\), and \(\Re\varphi=f\). Thus
\(\varphi(u)\ne0\) and \(\ker\varphi\subset\ker f\).
For \(h\in\ker\varphi\) and \(s\in\F\setminus\{0\}\), applying
\(g\le f\) at \(h/s\) gives \(\|h+sv\|\le B\|h+su\|\).
This holds also for \(s=0\) since \(B\ge1\). Hence
\[
             Ax=x+\frac{\varphi(x)}{\varphi(u)}(v-u)
\]
has the required properties, as \(A(h+su)=h+sv\). For \(v=0\)
it projects onto \(\ker\varphi\) along \(\F u\).
\end{proof}

The lower bound requires a single difference to test two
translates at once. The case \(v=0\) will also be used to
classify nonexpansive maps.

\begin{lemma}\label{lem:moment-colour}
Let \(X=L^p([0,1];E)\), \(u,v\in X\) and let \(\xi\) be a centered
finitely supported \(X\)-valued random variable. For every
\(\eps>0\) there is an \(R>0\) such that every finite coloring of
\(RB_X\) admits a same-colored difference \(h\) with
\[
      \big|\|z+h\|-\|z+\xi\|_{p,X}\big|<\eps
                                   \qquad(z=0,u,v).
\]
\end{lemma}

\begin{proof}
Put \(\gamma=\eps/8\). Approximate \(u,v\) within \(\gamma\)
by simple functions \(u_0,v_0\). Approximate each value of \(\xi\)
within \(\gamma/2\) by a simple function and subtract the mean of
the resulting random variable. This gives a centered \(\xi_0\)
with \(\|\xi-\xi_0\|_{p,X}<\gamma\).

Take a common partition for \(u_0,v_0\) and the values of \(\xi_0\).
Given \(N\), on each cell of positive measure use normalized
Lebesgue measure to realize \(N\) independent samples of the law
of \(\xi_0\) evaluated on that cell. Joining the cells gives
\(y_1,\ldots,y_N\in X\) with
\(\|z_0+y_i\|=\|z_0+\xi_0\|_{p,X}\) for \(z_0=0,u_0,v_0\).
By integration over the cells, the norm of each average of \(m\)
distinct samples equals the \(L^p(X)\)-norm of the average of
\(m\) independent copies of \(\xi_0\). This tends to zero by the
law of large numbers and bounded convergence. Fix \(m\ge2\)
making it less than \(\gamma\), independently of \(N\).

Set \(R=(m+1)(1+\|\xi_0\|_{p,X})/2\). Given a coloring of \(RB_X\),
choose \(N\) by Lemma~\ref{lem:ramsey} and form the samples for this
\(N\). That lemma gives a same-colored difference \(h\) within
\(\gamma\) of some \(y_i\). For \(z=0,u,v\) and its approximation
\(z_0\) we obtain
\[
 \big|\|z+h\|-\|z+\xi\|_{p,X}\big|
 \le 2\|z-z_0\|+\|h-y_i\|+\|\xi-\xi_0\|_{p,X}\le4\gamma .
\]
\end{proof}

\begin{proof}[Proof of Theorem~\ref{thm:secant}]
Let \(F\) satisfy the constraints in~\eqref{eq:secant} and put
\(L=\Lip(F)\). For every centered finite law \(\xi\) in \(X\)
we claim that
\begin{equation}\label{eq:lift}
                    \|v+\xi\|_{p,X}\le L\|u+\xi\|_{p,X}.
\end{equation}
For \(\eps>0\) take \(R\) from Lemma~\ref{lem:moment-colour}
for \(u,v,\xi\). Apply Lemma~\ref{lem:tel} with this radius and
\(\eta=\eps\). For the resulting coloring choose \(h\) as in
Lemma~\ref{lem:moment-colour}. Then
\[
 \|v+\xi\|_{p,X}\le\|v+h\|+\eps
     \le L\|u+h\|+2\eps
     \le L\|u+\xi\|_{p,X}+(L+2)\eps .
\]
Letting \(\eps\downarrow0\) proves~\eqref{eq:lift}. Thus
\(L\ge B_p(u,v)\).

Conversely, \(A\) from Lemma~\ref{lem:rankone} satisfies
\(Aa-Ab=Dv\) and \(A-I\) has finite rank. Since \(\Omega-\Omega\)
contains a neighborhood of zero in \(Z\),
\[
      B_p(u,v)\le\Lip(A|_\Omega)=\|A|_Z\|\le\|A\|\le B_p(u,v).
\]
This proves attainment. A constant translation adjusts the value
at \(b\) without changing the prescribed increment.
\end{proof}

\subsection{Identifying two points and the codimension threshold}

Set \(v=0\) in Theorem~\ref{thm:secant}. The minimizing projection
gives a hyperplane on which~\eqref{eq:one} holds with factor
\(B_p(u,0)\). Could one improve this factor by allowing a larger
codimension?

For \(u\in S_Z\) and \(r\ge1\) put
\[
 \kappa_r^Z(u)=
 \inf_{\substack{Y\subset Z\\ \codim_Z Y\le r}}
 \sup_{y\in Y}\frac{\|y\|}{\|y+u\|},\qquad
 \kappa_\infty^Z(u)=\inf_{r\ge1}\kappa_r^Z(u).
\]
We omit the superscript when \(Z=X\). The infimum is over closed
\(\F\)-linear subspaces and a zero denominator gives \(+\infty\).
The kernel of \(\varphi\) in Lemma~\ref{lem:rankone} for \(v=0\)
intersects \(Z\) in a hyperplane, so \(\kappa_1^Z(u)\le B_p(u,0)\).

\begin{theorem}\label{thm:direction-threshold}
Let \(X=L^p([0,1];E)\), \(u\in S_Z\) and \(C(u)=B_p(u,0)\),
with laws in the ambient space \(X\). For every \(r\ge1\),
\begin{equation}\label{eq:dirfactor}
 \kappa_\infty(u)=\kappa_r(u)=\kappa_\infty^Z(u)=\kappa_r^Z(u)=C(u).
\end{equation}
For any \(\Omega\) as above and distinct \(a,b\in\Omega\) with
\((a-b)/\|a-b\|=u\), this is also the minimum of \(\Lip(F)\) over
Lipschitz \(F:\Omega\to X\) with \(F-J_Z\) locally compact and
\(F(a)=F(b)\). The restriction of a projection on \(X\) with kernel
\(\F u\) attains it. For every \(\delta>0\) and \(n\ge1\),
\begin{equation}\label{eq:dirgrowth}
 \begin{aligned}
  1+\delta\ge C(u)&\quad\Longrightarrow\quad R_n^Z(u,\delta)=1,\\
  1+\delta< C(u)&\quad\Longrightarrow\quad R_n^Z(u,\delta)\ge c_{u,p,\delta}n
 \end{aligned}
\end{equation}
with \(c_{u,p,\delta}>0\) independent of \(n\), \(Z\) and its codimension.
\end{theorem}

To apply Lemma~\ref{lem:matrix} for the lower bound we must
place a finite sum inside \(Z\), taking its diagonal direction
to \(u\). Projecting the whole sum onto \(Z\) can distort its
norm. We therefore restrict to a subspace where this error
tends to zero, losing only a fixed number of dimensions.

\begin{lemma}\label{lem:diagonal}
Let \(X=L^p([0,1];E)\), \(u\in S_Z\), \(N\ge1\) and
\(\Delta_N x=N^{-1/p}(x,\ldots,x)\).
There are \(\F\)-linear maps \(J_k:\ell_p^N(X)\to X\) with
\[
 J_k\Delta_Nu=u,\qquad
 \sup_{\|w\|\le1}\big|\|J_kw\|-\|w\|\big|\longrightarrow0,\qquad
 J_kw\rightharpoonup N^{1/p-1}\sum_{j=1}^N w_j .
\]
If \(V\subset X\) is finite-dimensional and contains \(u\), set
\[
 W=\Big\{w\in\ell_p^N(V):\sum_{j=1}^N w_j\in\F u\Big\}.
\]
On \(W\) the first two conclusions hold with maps into \(Z\).
\end{lemma}

\begin{proof}
Partition \([0,1]\) into \(k\) intervals of equal length.
Subdivide each interval \(I\) into \(N\) equal parts \(I_j\)
and let \(\phi_{I,j}\) map \(I_j\) increasingly and affinely onto
\(I\), ignoring endpoints. For \(w=(w_1,\ldots,w_N)\) put
\[
       (U_kw)(s)=N^{1/p} w_j(\phi_{I,j}(s))
                         \qquad(s\in I_j).
\]
By change of variables, \(U_k\) is an isometry. The average of
\(U_kw\) on each \(I\) equals that of \(w_* = N^{1/p-1}\sum_j w_j\).
For continuous \(E\)-valued \(x\), uniform continuity gives
\(U_k\Delta_Nx\to x\) in norm. This holds for every \(x\in X\)
by density. To see \(U_kw\rightharpoonup w_*\), first take simple
\(w_j\). The functions \(U_kw,w_*\) then take values in a fixed
finite-dimensional subspace \(E_0\subset E\) and are uniformly
bounded in supremum norm. Equality of cell averages and uniform
continuity give coordinatewise convergence against continuous test
functions. The uniform bound extends this by density to all \(L^1\)
tests. On \(L^p([0,1];E_0)\) every \(f\in X^*\) is a finite sum
of coordinate tests in \(L^{p'}\subset L^1\), with \(p'=\infty\)
for \(p=1\). Density of simple functions and the isometry now give
weak convergence for arbitrary \(w\).

Take a norm-one functional \(f\) with \(f(\Delta_Nu)=1\) and put
\[
       J_kw=U_kw+f(w)(u-U_k\Delta_Nu).
\]
The correction tends to zero in operator norm. Choose a bounded
projection \(P:X\to Z\). For \(w\in W\), \(w_*\in\F u\subset Z\),
so \((I-P)J_kw\to0\) in norm by finite rank. This convergence is
uniform on \(B_W\) by finite dimensionality. Thus \(PJ_k|_W\) works.
\end{proof}

\begin{proof}[Proof of Theorem~\ref{thm:direction-threshold}]
The minimum and its attainment follow from Theorem~\ref{thm:secant}.
Intersecting the range of the projection with each section of \(Z\)
through \(u\) gives an admissible hyperplane at and above the
threshold. No admissible subspace contains \(u\).

For \(1+\delta<C(u)\) choose a finitely supported centered
\(\xi\) in \(X\) and put \(D=\max\{\|w\|:w\in\operatorname{supp}\xi\}\)
so that \(D>0\) and
\[
       \eta=\frac{\E\|\xi\|^p-(1+\delta)^p\E\|\xi+u\|^p}{D^p}>0 .
\]
Take \(V=\operatorname{span}_{\F}(\{u\}\cup\operatorname{supp}\xi)\)
and \(d=\dim_{\F}V\). Applying Lemma~\ref{lem:matrix} to
\(\xi/D,u/D\) gives
\[
       d_{\F}\,r(\ell_p^N(V),\Delta_Nu,\delta)\ge N\eta,
       \qquad d_{\F}=[\F:\R].
\]
Indeed, \((u/D,\ldots,u/D)=(N^{1/p}/D)\Delta_Nu\) determines
the same admissible subspaces as \(\Delta_Nu\), and the factor
\(d_{\F}\) in Lemma~\ref{lem:matrix} accounts for the real codimension.

Take \(N=\lceil n/d\rceil\). The space \(W\) in
Lemma~\ref{lem:diagonal} has codimension \(d-1\) in \(\ell_p^N(V)\)
since summation maps onto \(V\). Thus \(\dim_{\F} W=1+(N-1)d\le n\).
The maps into \(Z\) in that lemma are eventually injective on \(W\)
and send \(\Delta_Nu\) to \(u\). Enlarge their images to
\(n\)-dimensional sections of \(Z\), then pull back admissible
subspaces of codimension at most \(R_n^Z(u,\delta)\).
The projection argument in the proof of Lemma~\ref{lem:limit},
applied in the single direction \(\Delta_Nu\), gives an admissible
\(L\subset W\) with \(\codim_W L\le R_n^Z(u,\delta)\).
Since \(\Delta_Nu\in W\), the same \(L\) is admissible in
\(\ell_p^N(V)\), where its codimension is \(\codim_W L+d-1\). Hence
\[
 R_n^Z(u,\delta)\ge\max\{1,N\eta/d_{\F}-d+1\}
       \ge\frac{N\eta}{d_{\F}d}\ge\frac{\eta n}{d_{\F}d^2}.
\]
Here \(\max\{1,x-d+1\}\ge x/d\) for \(x\ge0\). The loss of
\(d-1\) depends only on the chosen law and direction.

If \(\kappa_\infty^Z(u)<C(u)\), some finite-codimensional subspace
of \(Z\) is admissible for a factor \(1+\delta<C(u)\), by scaling
over \(\F\). Its intersections with all sections contradict the
second line of~\eqref{eq:dirgrowth}. Together with
\(\kappa_\infty^Z(u)\le\kappa_r^Z(u)\le\kappa_1^Z(u)\le C(u)\)
this proves~\eqref{eq:dirfactor}, including the case \(Z=X\).
\end{proof}

\subsection{The threshold over all directions}

We now maximize \(C(u)\) over \(S_Z\). For a nonzero Banach space \(V\) define the centering constant
\[
          K_p(V)=\sup_{u\in S_V} B_p(u,0).
\]
It is the norm of \(f\mapsto f-\int_0^1 f\) on \(L^p([0,1];V)\).
Indeed, for simple \(f\) of nonzero mean divide its centered part
and its mean by the norm of the mean. Mean-zero functions give ratio
one, and simple functions are dense. Applying the estimate pointwise
and using constant functions or a single coordinate gives
\begin{equation}\label{eq:fubini-K}
        K_p(L^p([0,1];E))=K_p(\ell_p(E))=K_p(E).
\end{equation}
In fact for \(e\in S_E\) and scalar \(\psi\) of \(L^p\)-norm one,
\begin{equation}\label{eq:pure-direction}
        C(\psi e)=B_p(e,0) \quad\text{with laws in \(E\) on the right}.
\end{equation}
Apply the inequality in \(E\) pointwise after division by \(\psi(s)\)
where it is nonzero, and test with \(\psi\) times laws in \(E\)
for the reverse bound. For each \(e\) one can choose such a \(\psi\)
with \(\psi e\in Z\), since the map \(\psi\mapsto\psi e+Z\) has
finite rank. Thus \(\sup_{u\in S_Z} C(u)=K_p(E)\) for every \(Z\).

For the supremum over all directions the diagonal need no longer
be mapped to a prescribed vector. This allows us to pass from
Bochner spaces to spaces admitting the requisite finite sums.

\begin{corollary}\label{cor:sumthreshold}
Suppose \(X\) is an infinite-dimensional Banach space such that
\(\ell_p^N(V)\) embeds almost isometrically into \(X\) for every
finite-dimensional \(V\subset X\) and every \(N\ge1\).
For every \(\delta>0\), \(\RR_n(X,\delta)=1\) when
\(1+\delta\ge K_p(X)\), and
\(\RR_n(X,\delta)\ge c_{X,p,\delta}n\) for every \(n\) when
\(1+\delta<K_p(X)\), with \(c_{X,p,\delta}>0\).
If \(X\) is also asymptotically transitive, then
\(\kappa_\infty(X)=K_p(X)\).
\end{corollary}

\begin{proof}
Lemma~\ref{lem:rankone} gives an admissible hyperplane in every
direction at and above the threshold. Below it choose \(x\in S_X\)
and a centered finite law giving a ratio above \(1+\delta\)
in \(B_p(x,0)\). With \(V,d,\eta\) as in the proof of
Theorem~\ref{thm:direction-threshold},
Lemma~\ref{lem:matrix} and~\eqref{eq:transferrank} give
\(\RR_n(X,\delta)\ge(\eta/d_{\F})\lfloor n/d\rfloor\) for
\(n\ge d\). Use \(\RR_n\ge1\) for \(n<d\). Under asymptotic
transitivity Lemma~\ref{lem:direction} transfers these bounds to
every direction. Intersecting finite-codimensional subspaces with
sections as before gives \(\kappa_\infty(X)=K_p(X)\).
\end{proof}

For scalar functions \(C(u)\) is independent of \(u\).
To compute it we introduce the operators that will also give the
minimum at a prescribed perturbation size. On scalar \(L^p([0,1];\F)\) let
\[
  Mg=\Big(\int_0^1g\Big)\one,\qquad
  D_p^{\F}(t)=\|I-tM\| \qquad (t\ge0).
\]
These norms agree over both fields. Indeed, for \(z\in\C\),
\[
 |z|^p=\frac{\int_0^{2\pi}|\Re(e^{i\theta}z)|^p\,d\theta}
                   {\int_0^{2\pi}|\cos\theta|^p\,d\theta}
\]
by rotation. Apply the real estimate to \(\Re(e^{i\theta}g)\),
integrate in \(\theta\) and use Fubini. Since \(t\) is real this
gives \(D_p^{\C}(t)\le D_p^{\R}(t)\), and real functions give the
reverse bound. Write \(D_p(t)\) for the common value and set
\(K_p=K_p(\F)=D_p(1)\), \(\delta_p=K_p-1\).

In the real case Franchetti~\cite[Theorems~1--3]{frsmall} proved that \(K_p\) is
the sharp lower bound for norms of projections onto proper subspaces
of finite codimension in \(L^p\). For \(e=\one\) the lower bound
in~\eqref{eq:lp} also follows from the splitting argument in the
proof of his Theorem~2.

\begin{proposition}\label{prop:lp}
For \(X=L^p([0,1];\F)\), \(e\in S_Z\) and \(r\ge1\),
\begin{equation}\label{eq:lp}
                  \kappa_r^Z(e)=\kappa_r(e)=C(e)=K_p.
\end{equation}
Here \(K_1=2\), and \(K_p=1\) if and only if \(p=2\).
For \(n\ge1\) and \(\delta>0\), each of \(R_n^Z(e,\delta)\)
and \(\RR_n(\ell_p(\F),\delta)\) equals one if \(\delta\ge\delta_p\)
and is at least \(c_{p,\delta}n\) otherwise, with \(c_{p,\delta}>0\)
independent of \(Z,e,n\) and the field.
\end{proposition}

\begin{proof}
Take \(E=\F\) in~\eqref{eq:pure-direction} and apply
Theorem~\ref{thm:direction-threshold} to get~\eqref{eq:lp}.
Indicators of \([0,\theta]\) give ratios \(2(1-\theta)\) for
\(p=1\), approaching the upper bound two. For \(p=2\) use
orthogonality and for \(p\ne2\) use the strictly shorter translate
in Proposition~\ref{prop:law}. For the value of \(K_p\) when
\(1<p<\infty\), see Franchetti~\cite{franchetti} and
\cite[(1.6)--(1.9)]{ss}. The constant \(C_p\) in
M\'ori~\cite[Theorem~2.1, (2.2)]{mori} is \(K_p^p\).

At and above the threshold use Theorem~\ref{thm:direction-threshold}
for \(L^p\) and Corollary~\ref{cor:sumthreshold} for \(\ell_p\),
since \(\ell_p^N(\ell_p)\) is isometric to \(\ell_p\) and
\(K_p(\ell_p)=K_p\) by~\eqref{eq:fubini-K}. Below it choose by density a real simple \(f\)
with \(\|(I-M)f\|_p>(1+\delta)\|f\|_p\). Put \(t=\int f\ne0\)
and \(\zeta=f-t\). Both estimates hold with
\[
 c_{p,\delta}=
 \frac{\|\zeta\|_p^p-(1+\delta)^p\|f\|_p^p}{2\|\zeta\|_\infty^p}>0.
\]
Indeed, apply Proposition~\ref{prop:law} to \(\zeta,t\) for \(\ell_p\).
For \(L^p\) use \(\xi=(\zeta/t)e\) in the proof of
Theorem~\ref{thm:direction-threshold} with \(d=1\) and \(N=n\).
In both arguments \(d_{\F}\le2\), and the factor two in the
denominator can be omitted over \(\R\).
\end{proof}

In the vector-valued case we shall use
\begin{equation}\label{eq:range}
 K_p\le C(u)\le2,\qquad |C(u)-C(w)|\le2\|u-w\|
                              \qquad(u,w\in S_X).
\end{equation}
For the lower bound test on laws supported on \(\R u\). In
\eqref{eq:Buv} with \(v=0\) each ratio is at most two, and its
denominator is at least one and changes by at most \(\|u-w\|\).
This gives the remaining bounds.

\subsection{Prescribing the size of the perturbation}

How much of the bound \(B_p(u,v)\) remains if we prescribe only
\(\|v-u\|\), the ratio \(\|K(a)-K(b)\|/\|a-b\|\)?

For Lipschitz perturbations on spaces with the Daugavet property
see Kadets, Mart\'in, Mer\'i and Werner~\cite{kmmw}.
For \(1<p<\infty\), \(p\ne2\), Popov~\cite[p.~309, after Theorem~6.8]{pop}
attributes to Benyamini and Lin a positive lower bound for
\(\|I+T\|-1\) in terms of \(\|T\|>0\) for compact linear operators
\(T\) on scalar \(L^p\).
Shargorodsky and Sharia~\cite[Theorem~3.4]{ss} proved that for
compact \(T\) on scalar \(L^p\),
\[
       \|I-T\|+\inf_{\|x\|=1}\|tx-Tx\|\ge D_p(t)
                  \qquad(t\ge0).
\]
We obtain \(\|I-T\|\ge D_p(\|T\|)\) for such \(T\) by
considering increments of nonlinear perturbations.

\begin{theorem}\label{thm:profile}
Let \(X=L^p([0,1];E)\) and let \(Z,\Omega\) be as above. For every
locally compact Lipschitz map \(K:\Omega\to X\),
\begin{equation}\label{eq:profile}
                  \Lip(J_Z+K)\ge D_p(\Lip(K)).
\end{equation}
In the scalar case, for each \(t\ge0\),
\begin{equation}\label{eq:minprofile}
 \min_{\substack{K:\Omega\to X\ \mathrm{locally\ compact}\\
                  \Lip(K)=t}}\Lip(J_Z+K)=D_p(t).
\end{equation}
An extremal perturbation \(K\) is the restriction to \(\Omega\)
of a linear map of rank at most one. In particular \(D_1(t)=1+t\) and
\(D_2(t)=\max\{1,|1-t|\}\).
\end{theorem}

The lower bound is already a consequence of the moment inequality
on the real plane spanned by \(u,v\). For attainment in the scalar
case one cannot simply restrict \(-tM\) to \(Z\), since \(Z\) may
lie in \(\ker M\). Instead we use a mean with a density determined
by a unit vector of \(Z\).

\begin{proof}
Write \(F=J_Z+K\) and \(L=\Lip(F)\). Fix distinct \(a,b\in\Omega\)
and take \(u,v\) as in~\eqref{eq:uv}. By~\eqref{eq:lift},
\(\|v+\xi\|_{p,X}\le L\|u+\xi\|_{p,X}\) holds for every finitely supported
centered law on \(X\). In particular \(L\ge B_p(u,v)\ge1\).

Set \(t=\|v-u\|\). We show \(D_p(t)\le L\), which is immediate
for \(t=0\). Otherwise put \(e=(v-u)/t\), \(x=u/t\) and
\(V=\operatorname{span}_{\R}\{x,e\}\) in the underlying real space.
For every finitely supported
\(V\)-valued random variable \(W\) of mean \(x\), take
\(\xi=t(W-x)\) in~\eqref{eq:lift}. This gives
\[
                  \E\|W+e\|^p\le L^p\E\|W\|^p.
\]
Lemma~\ref{lem:support} at \(x\) yields \(f\in V^*\) satisfying
\[
         \|w+e\|^p-L^p\|w\|^p\le f(w-x)\qquad(w\in V).
\]
For \(s\ge0\) take \(w=se\). For \(s<0\) take \(w=sd\) with
\(d\in S_V\) and \(f(d)=\|f\|\), and use
\(\|sd+e\|\ge |1+s|\). Since \(\|x\|=1/t\), both choices give
\[
            |1+s|^p-L^p|s|^p\le\|f\|(s+1/t).
\]
For real \(g\in L^p[0,1]\) with mean \(\mu\ne0\), substitute
\(s=-g/(t\mu)\) and integrate. The right side has integral zero,
so \(\|g-t\mu\one\|_p\le L\|g\|_p\). For \(\mu=0\) use \(L\ge1\).
Thus \(D_p(t)=D_p^{\R}(t)\le L\).

Taking pairs for which \(t=\|Ka-Kb\|/\|a-b\|\) tends to \(\Lip(K)\)
gives~\eqref{eq:profile} by continuity of \(D_p\).

For the scalar upper bound take any \(u\in S_Z\). Put
\(S=\{s:u(s)\ne0\}\) and \(d\mu_u=|u|^p\,ds\) on \(S\).
The rank-one projection
\[
      P_ug=\left(\int_S(g/u)\,d\mu_u\right)u
           =\left(\int_S g|u|^{p-2}\overline u\,ds\right)u
\]
uses the sign functional \(\overline u/|u|\) on \(S\), zero
elsewhere, when \(p=1\). Multiplication by \(u\) maps
\(L^p(S,\mu_u)\) isometrically onto the functions supported on
\(S\) and intertwines the mean projection with \(P_u\) there.
In particular \(\|P_u\|=\|P_u|_Z\|=1\) since \(P_uu=u\).
The norm of the mean perturbation on \(L^p(S,\mu_u)\) is \(D_p(t)\).
Indeed, both probability spaces are nonatomic, so they realize the same
finite laws, and simple functions are dense. On the complementary
summand \(I-tP_u\) acts as the identity. Since \(D_p(t)\ge1\),
the \(p\)-sum gives \(\|I-tP_u\|=D_p(t)\).
Thus \(K=-tP_u|_\Omega\) satisfies \(\Lip(K)=t\) and
\(\Lip(J_Z+K)=\|(I-tP_u)|_Z\|\le D_p(t)\). The opposite inequality
follows from~\eqref{eq:profile}.

For \(p=1\), testing \(I-tM\) on \(\theta^{-1}\one_{[0,\theta]}\)
and letting \(\theta\downarrow0\) gives the lower bound \(1+t\).
The triangle inequality gives the reverse bound. For \(p=2\), use the orthogonal decomposition into
the constants and the mean-zero functions.
\end{proof}

Testing on mean-zero functions gives \(D_p(t)\ge D_p(0)=1\).
Convexity therefore makes \(D_p\) nondecreasing on \([0,\infty)\).
For general \(E\) we minimize over both directions in the
two-point formula to find the optimal linear lower bound in \(t\).

Following Mart\'in~\cite{martin}, we define the Daugavetian index
\(\operatorname{daug}(V)\) of an infinite-dimensional Banach space
\(V\) over \(\F\) to be the largest \(c\ge0\) such that
\(\|I+T\|\ge1+c\|T\|\) for every compact \(\F\)-linear \(T:V\to V\).

\begin{theorem}\label{thm:vector-profile}
For arbitrary \(E\), \(X=L^p([0,1];E)\), \(Z,\Omega\) as above
and \(t\ge0\), one has
\begin{equation}\label{eq:vector-inf}
 \inf_{\substack{K:\Omega\to X\ \mathrm{locally\ compact}\\
                  \Lip(K)=t}}\Lip(J_Z+K)
     =\inf_{u\in S_Z,\,e\in S_X} B_p(u,u+te)
     =\inf_{u,e\in S_X} B_p(u,u+te).
\end{equation}
The same value is obtained by taking both \(u,e\in S_Z\), or
by taking only \(K=T|_\Omega\) with \(T\in\B(X)\),
\(\rank_{\F}T\le1\) and \(T(Z)\subset Z\).
On each such domain the optimal coefficient in
\(\Lip(J_Z+K)\ge1+c\Lip(K)\) for locally compact Lipschitz \(K\) is
\[
                 c=\operatorname{daug}(Z)=\operatorname{daug}(X).
\]
Over \(\C\) these indices have the same value on the realifications.
\end{theorem}

\begin{proof}
For \(t=0\) the three infima are one. For \(t>0\) take pairs with
increment ratios \(t_j\to t\) for \(K\), writing the normalized
increments as \(t_j e_j\). Apply Theorem~\ref{thm:secant} and use
that \(B_p(u,\cdot)\) is \(1\)-Lipschitz by~\eqref{eq:Buv}. This
bounds the first infimum below by the second. Conversely, given
\(u\in S_Z\) and \(e\in S_X\), take \(A\) from
Lemma~\ref{lem:rankone} with \(v=u+te\). Then
\(\|(A-I)|_Z\|\ge t\). With \(\alpha=t/\|(A-I)|_Z\|\),
the perturbation \(K=\alpha(A-I)|_\Omega\) has Lipschitz constant
\(t\), while
\[
 \Lip(J_Z+K)\le 1-\alpha+\alpha\|A\|\le B_p(u,u+te).
\]

It remains to put both vectors in \(Z\) without changing their
moment ratio. Fix \(u,e\in S_X\) and let \(Q:X\to X/Z\)
be the quotient map. In the real \(L^\infty\) unit ball consider
the constraints \(Q(gu)=Q(ge)=0\). These are finitely many weak-star
continuous real equations. Indeed, for \(f\in X^*\) the map
\(g\mapsto f(gu)\) on scalar \(L^p(\|u\|^p\,ds)\) is integration
against an \(L^1(ds)\) density by scalar duality, and likewise for
\(e\). By weak-star compactness and Krein--Milman the nonempty
convex solution set has an extreme point \(g\). If
\(|g|\le1-\eps\) on a set of positive measure, split it into more
positive-measure pieces than there are real equations. A nonzero
real linear combination of their indicators solves the homogeneous
equations and, after rescaling, can be added to or subtracted from
\(g\), a contradiction. Thus \(|g|=1\) almost everywhere.
Multiplication by \(g\) is a surjective isometry sending both
\(u,e\) into \(S_Z\) and preserving~\eqref{eq:Buv}.
When \(u,e\in Z\), the operator \(A-I\) constructed above has
range in \(\F e\subset Z\), proving the rank assertion.

Subtract one, divide by \(t\) and take the infimum over \(t>0\).
The resulting coefficient is independent of \(Z,\Omega\).
With \(\Omega=Z\), the class of perturbations contains all
compact linear operators from \(Z\) to \(Z\), and the subclass
of rank-one operators from \(Z\) to \(Z\) already gives the same
infimum. This identifies the coefficient with the index of \(Z\),
including \(Z=X\), also if compact real-linear maps are allowed
on the underlying real space.
\end{proof}

For \(E=\F\) the index can be computed from the right derivative
of \(D_p\) at zero. The resulting coefficient works for every \(E\).

\begin{corollary}\label{cor:bestcoef}
For the maps in Theorem~\ref{thm:profile} one has
\[
            \Lip(J_Z+K)\ge1+c_p\Lip(K),
\]
where
\[
 c_1=1,\qquad
 c_p=\left(\sup_{b>0}\frac{|b-b^{p-1}|}{1+b^p}\right)^2
                 \quad(1<p<\infty).
\]
For scalar \(L^p([0,1];\F)\) this coefficient is optimal for each
\(Z,\Omega\) and equals the Daugavetian index of the whole space.
In particular \(c_2=0\) and \(c_p>0\) for \(p\ne2\).
\end{corollary}

\begin{proof}
By convexity and~\eqref{eq:minprofile} the best scalar coefficient
is \(\inf_{t>0}(D_p(t)-1)/t=D'_p(0+)\). It works for every \(E\)
by~\eqref{eq:profile}, and the index assertion follows from
Theorem~\ref{thm:vector-profile}. The case \(p=1\) follows from \(D_1(t)=1+t\).

For \(1<p<\infty\) use \(D_p=D_p^{\R}\). Put \(J(s)=|s|^{p-2}s\) for \(s\ne0\)
and \(J(0)=0\). Uniform smoothness of \(L^p\) gives
\[
 \|g-tMg\|_p=1-t(\E g)(\E J(g))+o(t)
                 \qquad(\|g\|_p=1)
\]
uniformly in \(g\), since \(\|Mg\|_p\le1\). Taking suprema and
using homogeneity gives
\[
           D'_p(0+)=\sup_{g\ne0}
           \frac{-(\E g)(\E J(g))}{\E|g|^p}.
\]
By density it suffices to consider simple functions. With the
values and the mean fixed, an upper bound on the quotient becomes
a linear inequality in the masses after multiplication by the
denominator. At an extreme point at most two masses are positive,
since the total mass and mean impose only two linear equations.
Laws of one sign give nonpositive quotients. For the remaining
two-point laws take values \(1,-a\), \(a>0\), with mass ratio
\(\theta:1\). The quotient is
\[
 \frac{(a-\theta)(\theta-a^{p-1})}{(1+\theta)(\theta+a^p)}
 =\frac{a+a^{p-1}-(\theta+a^p/\theta)}
            {1+a^p+(\theta+a^p/\theta)}.
\]
It is maximal at \(\theta=a^{p/2}\). Substituting \(a=b^2\)
gives the stated formula.
\end{proof}

\subsection{Nonexpansive maps and the Hilbert summand}

To decide whether the displacement can vary, we return to
partitions in one direction. Here no symmetry is assumed.

\begin{lemma}\label{lem:partition-factor}
For \(X=L^p([0,1];E)\) and \(u\in S_X\), the partition condition
\eqref{eq:part-test} in direction \(u\) holds if and only if
\(C(u)=1\). The same holds when \(t\) is restricted to \(\R\).
\end{lemma}

\begin{proof}
When \(C(u)=1\), the range of the contractive projection along
\(u\) in Theorem~\ref{thm:direction-threshold} gives
a hyperplane admissible for \((u,\delta)\) for every \(\delta>0\).
The quotient partition in Section~\ref{sec:nonlinear} gives
\eqref{eq:part-test} in the same direction.

If \(C(u)>1\), choose a centered finite law with
\(\Delta=\|\xi\|_{p,X}-\|u+\xi\|_{p,X}>0\). Take \(R\) from
Lemma~\ref{lem:moment-colour} with \(v=0\) and \(\eps<\Delta/4\).
Color \(w\in RB_X\) by
the part containing \(w/R\) in a partition satisfying
\eqref{eq:part-test} for real parameters with tolerance \(\Delta/(2R)\).
The resulting difference \(h\) satisfies
\(\|h\|-\|h+u\|>\Delta/2\), contradicting~\eqref{eq:part-test}
after division by \(R\) with \(t=1/R\).
\end{proof}

\begin{corollary}\label{cor:bochner}
Suppose \(p\ne2\) and let \(\Omega\) be a nonempty connected open
subset of \(X=L^p([0,1];E)\). Every continuous locally compact
accretive map \(\Omega\to X\) is constant. Every nonexpansive map
\(\Omega\to X\) with locally compact displacement is the restriction
of a translation.
\end{corollary}

\begin{proof}
By Proposition~\ref{prop:lp} and~\eqref{eq:range},
\(C(u)\ge K_p>1\) in every direction. Lemma~\ref{lem:partition-factor}
and Proposition~\ref{prop:increment-partition} rule out a nonzero
increment of an accretive map as above along any segment in
\(\Omega\). Connectedness gives constancy. Apply this to \(I-F\)
for the second assertion.
\end{proof}

The nonatomic hypothesis matters. On \(\ell_p\) the projection
\((x_1,x_2,\ldots)\mapsto(0,x_2,\ldots)\) is nonexpansive and has
rank-one displacement for every \(1\le p<\infty\).

For \(p=2\) the scalar threshold is one. Which directions
of \(L^2([0,1];E)\) still have threshold one?

For a Banach space \(V\) let \(H(V)\) consist of zero and the
vectors \(h\ne0\) such that \(V=\F h\oplus_2 W\) for some closed
\(\F\)-subspace \(W\). Write \(V=H(V)\oplus_2 Y_V\) for the
decomposition into its Hilbert summand and its complement.
For real spaces this decomposition is due to Aizpuru and
Garc\'ia-Pacheco~\cite[Theorems~4.2 and~4.3]{agp}. Below we
verify it over both fields.

\begin{theorem}\label{thm:endpoint}
Let \(X=L^2([0,1];E)=H\oplus_2 Y\), where
\(H=L^2([0,1];H(E))\) and \(Y=L^2([0,1];Y_E)\). Let \(P\) be
the projection onto \(H\) and \(\Omega\subset X\) a nonempty
connected open set.
\begin{itemize}
\item[\rm (a)] The continuous locally compact accretive maps
\(A:\Omega\to X\) are precisely the maps
\[
                 A(h+y)=a(h)+c\qquad(h+y\in\Omega),
\]
where \(c\in Y\) and \(a:P\Omega\to H\) is continuous, locally
compact and accretive.
\item[\rm (b)] The nonexpansive maps \(F:\Omega\to X\) with locally
compact displacement are precisely the maps
\[
                 F(h+y)=G(h)+y+c\qquad(h+y\in\Omega),
\]
where \(c\in Y\) and \(G:P\Omega\to H\) is nonexpansive with
locally compact displacement.
\end{itemize}
In particular, every such \(A\) is constant and every such \(F\)
is the restriction of a translation if and only if \(H(E)=\{0\}\).
\end{theorem}

We will identify the directions with \(C(u)=1\) and show that
the displacement is constant on each fiber of \(P\), even when
the intersection of that fiber with \(\Omega\) is disconnected.

On the underlying real space, put \(q(x)=\|x\|^2\). A vector \(h\)
spans a real \(L^2\)-summand or is zero if and only if there is a
continuous real-linear functional \(\ell_h\) such that
\begin{equation}\label{eq:hilbert-direction}
 q(x+th)=q(x)+2t\ell_h(x)+t^2q(h)\qquad(x\in V,\ t\in\R).
\end{equation}
Indeed, expand the square on \(\R h\) in the direct sum. Conversely,
the identity gives \(\ell_h(h)=q(h)\) and, for \(h\ne0\), the
required decomposition with real complement \(\ker\ell_h\).
These vectors form a closed real subspace \(H_0\). In fact
\(\ell_h(x)=(q(x+h)-q(x-h))/4\) and
\(|\ell_h(x)|\le\|h\|\|x\|\) by nonnegativity of the quadratic,
so the identity passes to limits. It is stable under real scaling,
and two successive translations give the identity for \(h+k\)
with \(\ell_{h+k}=\ell_h+\ell_k\). Interchanging \(h,k\) gives
\(\ell_h(k)=\ell_k(h)\). Thus \((x,h)\mapsto\ell_h(x)\) on
\(H_0\) is a real inner product inducing its norm. For \(x\in V\),
the functional \(h\mapsto\ell_h(x)\) on \(H_0\) has a Riesz
representative \(P_0x\). By~\eqref{eq:hilbert-direction} this yields
\(V=H_0\oplus_2 Y_V\) over \(\R\), where
\(Y_V=\bigcap_{h\in H_0}\ker\ell_h\).

Every surjective real-linear isometry preserves both summands by
the identity. In particular, over \(\C\) both are invariant under
multiplication by \(i\), and \(H_0\) is complex Hilbert by
polarization. Each complex line in \(H_0\) is therefore a complex
\(L^2\)-summand of \(V\). Conversely, such a complex line splits
over \(\R\) into two orthogonal real lines. Thus in both fields
\(H(V)=H_0\) and \(V=H(V)\oplus_2 Y_V\) over \(\F\).

For \(u\in S_V\) put \(b_V(u)=B_2(u,0)\). For \(X=L^2([0,1];E)\) we have \(b_X(u)=C(u)\) on \(S_X\).

\begin{lemma}\label{lem:hilbert-direction}
For every Banach space \(V\) and \(u\in S_V\),
\(b_V(u)=1\) if and only if \(u\in H(V)\). Moreover,
\[
                   H(X)=L^2([0,1];H(E)).
\]
\end{lemma}

\begin{proof}
Taking expectations in~\eqref{eq:hilbert-direction} for centered laws gives \(b_V(u)=1\)
when \(u\in H(V)\), since \(b_V(u)\ge1\).

For the converse we keep track of the error when \(b_V(u)>1\).
This will distinguish rigidity from a positive uniform bound in
Theorem~\ref{thm:slope}.
Put \(b=b_V(u)\) and \(\eta=1-b^{-2}\).
Lemma~\ref{lem:support} on the realification at zero applied to
\(g(x)=b^{-2}q(x)-q(x+u)\) gives, on negating the supporting
functional and rescaling \(x\) by \(1/t\) for \(t\ne0\), a
continuous real-linear \(\lambda\) with
\begin{equation}\label{eq:approx-summand}
        q(x+tu)-q(x)\ge t\lambda(x)-\eta q(x)
                            \qquad(x\in V,\ t\in\R).
\end{equation}
Taking \(x=\pm u,t=1\) gives \(1-\eta\le\lambda(u)\le3+\eta\).
Apply~\eqref{eq:approx-summand} in both directions on the \(k\)
equal subintervals from \(x\) to \(x+su\). The two sums of the
linear terms are \(s\lambda(x)+\frac{k\pm1}{2k}s^2\lambda(u)\), so
\[
 \left|q(x+su)-q(x)-s\lambda(x)-\tfrac12s^2\lambda(u)\right|
 \le 2s^2/k+k\eta(\|x\|+|s|)^2.
\]
Taking \(x=0,s=1\) first gives \(|1-\lambda(u)/2|\le2/k+k\eta\).
Consequently
\begin{equation}\label{eq:quadratic-error}
 |q(x+su)-q(x)-s\lambda(x)-s^2|
              \le(4/k+3k\eta)(q(x)+s^2).
\end{equation}
For \(b=1\) let \(k\to\infty\) to obtain~\eqref{eq:hilbert-direction}
with \(\ell_u=\lambda/2\).

The decomposition of \(E\) gives \(L^2([0,1];H(E))\subset H(X)\).
Conversely, for \(h\in H(X)\) each \(\one_D h\) also lies in \(H(X)\),
since multiplication by \(\one_D\) is the average of the identity
and an isometric sign change. For a nonzero \(e\) in the support
of the law of \(h\), let \(D_n=\{\|h-e\|<1/n\}\), of positive measure.
Then \(h_n=|D_n|^{-1/2}\one_{D_n}h\) differs in norm by at most
\(1/n\) from \(|D_n|^{-1/2}\one_{D_n}e\). Normalizing both vectors
for large \(n\) and using~\eqref{eq:range} and~\eqref{eq:pure-direction}
gives \(b_E(e/\|e\|)=\lim_n C(h_n/\|h_n\|)=1\), so \(e\in H(E)\).
The support has full measure for the law of \(h\) since \(h\) is
essentially separably valued.
\end{proof}

\begin{proof}[Proof of Theorem~\ref{thm:endpoint}]
For \(A\) as in \({\rm (a)}\), Proposition~\ref{prop:increment-partition}
and Lemma~\ref{lem:partition-factor} give \(C(u)=1\) for the direction
\(u\) of every nonzero increment along a segment in \(\Omega\).
By Lemma~\ref{lem:hilbert-direction} each such increment lies in \(H\).
Since \(\Omega\) is polygonally connected, all differences of values
of \(A\) lie in \(H\). Thus \((I-P)A\) is a constant \(c\).

Squaring the accretivity inequality, canceling the \(Y\)-terms
and letting the positive parameter tend to zero gives
\[
          \Re\langle Px-Px',A(x)-A(x')\rangle\ge0
                                      \qquad(x,x'\in\Omega).
\]
If \(Px=Px'\), replace \(x\) by \(x+tk\) for \(k\in H\) and small
\(t\) of either sign. Continuity gives
\(\Re\langle k,A(x)-A(x')\rangle=0\) for every \(k\in H\). Hence
\(A(x)=a(Px)+c\) with \(a\) well defined on \(P\Omega\).
The displayed inequality gives accretivity of \(a\). Near each
\(h_0=Px_0\), \(x_0\in\Omega\), the map \(h\mapsto x_0+h-h_0\)
is a continuous section of \(P\) into \(\Omega\), so \(a\) is
continuous and locally compact. Conversely, composition with \(P\)
preserves these properties and the squared norm identity gives
accretivity on \(\Omega\).

For \({\rm (b)}\), apply \({\rm (a)}\) to \(A=I-F\). This gives
the required form with \(G=I_H-a\) and the opposite \(Y\)-constant.
Canceling the squared distance of the \(Y\)-coordinates shows that
nonexpansiveness of \(F\) is equivalent to that of \(G\). Local
compactness of the displacement passes in both directions by the
same projection and local sections. If \(H\ne\{0\}\), a rank-one
orthogonal projection on \(H\) gives a nonconstant \(a\) on the open
set \(P\Omega\), and \(G=I_H-a\) is nonexpansive.
\end{proof}

\subsection{When does rigidity give a positive uniform bound?}

Theorem~\ref{thm:endpoint} rules out nonconstant locally compact
displacements of nonexpansive maps on connected open sets precisely when \(b_E(e)>1\) for every
\(e\in S_E\). A positive uniform coefficient requires a lower
bound strictly greater than one on the entire unit sphere.

For a nonzero Banach space \(V\) let \(m(V)=\inf_{u\in S_V}b_V(u)\).
For \(X=L^2([0,1];E)\), let \(c(X)\) be the optimal coefficient
in Theorem~\ref{thm:vector-profile}, common to all \(Z,\Omega\).
Define
\[
 d_2(E)=\inf\big\{\|T\|\|T^{-1}\|:
       T\colon E\to\F\oplus_2 W\ \text{is an isomorphism onto}\big\},
\]
where \(W\) ranges over Banach spaces over \(\F\), including zero.

\begin{theorem}\label{thm:slope}
For \(X=L^2([0,1];E)\) and \(m=m(E)\) one has \(m(X)=m\) and
\[
              \frac{(m-1)^2}{2(5m-1)}\le c(X)\le m-1.
\]
Moreover, \(c(X)>0\) if and only if \(d_2(E)>1\).
\end{theorem}

For the lower bound we test an increment against a distribution
in the opposite direction. The estimate~\eqref{eq:quadratic-error}
then relates \(m(E)\) to the distortion of a decomposition.

\begin{proof}
Equation~\eqref{eq:pure-direction} gives \(m(X)\le m(E)\).
Conversely, let a simple \(u\in S_X\) take nonzero values
\(r_i e_i\), \(r_i>0\), \(e_i\in S_E\), on disjoint sets. For each
\(i\) take a centered law with ratio greater than \(m(E)-\eps\) at
\(e_i\), where \(0<\eps<1\). Realize the laws on a common finite
probability space and multiply by \(r_i\) on the corresponding sets,
taking zero where \(u=0\). Integrating the squared inequalities gives
\(b_X(u)\ge m(E)-\eps\). Pass to general \(u\) by density and
the continuity in~\eqref{eq:range}.

By Theorem~\ref{thm:direction-threshold} there is a projection \(A\)
with kernel \(\F u\) and norm \(b_X(u)\). Taking \(K=A-I\), for
which \(\|K\|\ge1\), and then taking the infimum over \(u\) gives
the upper bound. For the lower bound we may work with \(Z=\Omega=X\)
by Theorem~\ref{thm:vector-profile}. Write \(F=I+K\) and \(L=\Lip(F)\).
Since \(L\ge1\) by Theorem~\ref{thm:secant}, we may assume \(m>1\)
and \(K(a)\ne K(b)\) for some \(a,b\in\Omega\). Put \(D=\|a-b\|\),
\(u=(a-b)/D\) and \(te=(K(a)-K(b))/D\), with \(t>0\) and \(e\in S_X\).
For \(1<r<m\), use \(b_X(-e)\ge m\) to choose a centered law \(\xi\)
with
\[
      A_0=\|\xi\|_{2,X}>r B_0,\qquad B_0=\|\xi-e\|_{2,X}\ge1.
\]
Put \(s=4/(A_0-B_0)\) and \(w=u+s\xi\). Applying~\eqref{eq:lift}
to \(s\xi\) gives \(\|w+te\|_{2,X}\le L\|w\|_{2,X}\). Omitting
the auxiliary norm subscripts and using convexity, we obtain
\[
 (L-1)\|w\|\ge\|w+te\|-\|w\|
    \ge(t/s)\big(\|w\|-\|w-se\|\big)
    \ge(t/s)\big(s(A_0-B_0)-2\big).
\]
Since \(\|w\|\le1+sA_0\), this yields
\[
 L-1\ge t\,\frac{(A_0-B_0)^2}{2(5A_0-B_0)}
          \ge t\,\frac{(r-1)^2}{2(5r-1)}.
\]
The last inequality uses \(B_0\ge1\) and monotonicity of
\((r-1)^2/(5r-1)\) for \(r>1\). Take the supremum of \(t\) over
all pairs and let \(r\uparrow m\).

It remains to show that \(m(E)=1\) if and only if \(d_2(E)=1\).
An isomorphism \(T\) in the definition of \(d_2(E)\) sends some
\(u\in S_E\) to the scalar axis. Every centered law \(\xi\) in \(E\)
satisfies \(\E\|Tu+T\xi\|^2=\|Tu\|^2+\E\|T\xi\|^2\).
Hence \(b_E(u)\le\|T\|\|T^{-1}\|\), giving \(m(E)\le d_2(E)\).

Conversely, take \(u\in S_E\), \(\eta=1-b_E(u)^{-2}\) and
\(\lambda\) from~\eqref{eq:approx-summand}. Let \(\varphi=\lambda\) over
\(\R\) and \(\varphi(x)=\lambda(x)-i\lambda(ix)\) over \(\C\).
Then \(\Re\varphi(u)=\lambda(u)>0\), so \((s,x)\mapsto x+su\)
maps \(\F\oplus_2\ker\varphi\) bijectively onto \(E\).
If \(s\ne0\), write \(s=\theta|s|\) with \(|\theta|=1\).
For \(x\in\ker\varphi\) also \(\overline\theta x\in\ker\lambda\).
Apply~\eqref{eq:quadratic-error} to \(\overline\theta x\) and \(|s|\). This gives
\[
 \big|\|x+su\|^2-\|x\|^2-|s|^2\big|
       \le \alpha(\|x\|^2+|s|^2),\qquad \alpha=4/k+3k\eta .
\]
The estimate is immediate for \(s=0\). For \(\alpha<1\) the
distortion is at most \(\sqrt{(1+\alpha)/(1-\alpha)}\).
When \(m(E)=1\), choose \(k\) large and then \(u\) with \(\eta\)
arbitrarily small. This makes \(\alpha\) arbitrarily small and
gives \(d_2(E)=1\).
\end{proof}

Thus the distinction is between having a Hilbert line as a summand
and admitting decompositions with distortions tending to one.
The following example separates the two conditions.

\begin{corollary}\label{cor:no-slope}
Over either field there is a Banach space \(E\) isomorphic to a Hilbert space
such that on every nonempty connected open subset of \(X=L^2([0,1];E)\)
all nonexpansive maps into \(X\) with locally compact displacement
are restrictions of translations, yet \(c(X)=0\).
\end{corollary}

\begin{proof}
Take \(E=(\bigoplus_{j\ge1}\ell_{2+1/j}^{\,2}(\F))_2\). Each coordinate
projection is the average of the identity and an isometric sign
change, so it preserves \(H(E)\). A nonzero vector in \(H(E)\) would
thus give a nonzero \(L^2\)-summand vector in some two-dimensional
block by restriction of~\eqref{eq:hilbert-direction}. By the
identification of the real and scalar summands above, that block
would split into two orthogonal \(\F\)-lines and hence be Hilbert,
contrary to the parallelogram test on the two
coordinate vectors. Hence \(H(E)=\{0\}\). Replacing just the \(j\)-th
block by a Euclidean plane has distortion at most
\(2^{1/2-1/(2+1/j)}\), tending to one. Thus \(d_2(E)=1\), while
replacing all blocks simultaneously gives a Hilbert norm of distortion
at most \(2^{1/6}\). Apply Theorems~\ref{thm:endpoint} and~\ref{thm:slope}.
\end{proof}

\section{Isometries, operator algebras and equivalent norms}\label{sec:operators}

Let \(U,V\) be surjective linear isometries of \(X\). If \(U-V\)
is compact, Theorem~\ref{thm:finite-domain} applied to
\(V^{-1}U-I\) gives \(U=V\) whenever \(X\) is asymptotically
transitive and non-Hilbert. How much of the distance between
\(U\) and \(V\) can one recover from their images in the Calkin
algebra? What if the difference is only strictly singular?

We use the second question to test for almost transitive
renormings. All operators are \(\F\)-linear.

\subsection{Restrictions to subspaces of finite codimension}

For a closed subspace \(Z\subset X\) of finite codimension and a
bounded operator \(A\colon Z\to X\), put
\[
 \ell_Z(A)=\inf\{\|A|_Y\|: Y\subset Z\text{ closed},\,
                                 \dim_{\F}(Z/Y)<\infty\}.
\]
This is the seminorm \(\|\cdot\|_m\) of Lebow and
Schechter~\cite[p.~1323]{ls}. For complex \(A\) the value is
unchanged by realification, since every real subspace \(Y\) of
finite codimension contains the complex subspace \(Y\cap iY\)
of finite codimension. Write \(\ell=\ell_X\).

For every compact \(K\colon Z\to X\), \(\ell_Z(K)=0\). Indeed,
take a finite \(\eps\)-net \((z_i)\) for \(K(B_Z)\) and choose
\(f_i\in S_{X^*}\) with \(f_i(z_i)=\|z_i\|\). If
\(x\in B_Z\cap\bigcap_i\ker(f_i K)\) and \(\|Kx-z_i\|\le\eps\),
then \(\|z_i\|=|f_i(z_i-Kx)|\le\eps\), so \(\|Kx\|\le2\eps\).

For \(A\in\B(X)\), let \(\|A\|_{\ess}\) denote its quotient norm
in the Calkin algebra \(\B(X)/\K(X)\), where \(\K(X)\) is the
closed ideal of compact operators. Since
\(\ell(A)\le\|A-K\|+\ell(K)\) for every \(K\in\K(X)\), we have
\begin{equation}\label{eq:essential}
             0\le\ell(A)\le\|A\|_{\ess}\le\|A\|.
\end{equation}

For a compact perturbation the seminorm vanishes. In general it
bounds the error in the partition argument of
Section~\ref{sec:nonlinear}.

\begin{theorem}\label{thm:D}
Let \(X\) be asymptotically transitive and suppose its norm is
not induced by an inner product. For all closed subspaces
\(Z\subset X\) of finite codimension, all bounded \(T\colon Z\to X\)
and all \(g\in G\),
\[
     \ell_Z(T-gJ_Z)+(\|T\|-1)_+\ge c_X\|T-gJ_Z\|,
     \qquad c_X=\frac{d^2}{8\tau(2+d/4)},
\]
where \(d,\tau\) are as in~\eqref{eq:colour-drop} for the
underlying real space.
\end{theorem}

\begin{proof}
Take \(R,d,\tau\) from Lemma~\ref{lem:samples} and
Proposition~\ref{prop:colours} on \(X_{\R}\). Put
\(s=d/4\), \(A=g^{-1}T-J_Z\) and \(L=\|T\|\).
For \(u\in S_Z\) with \(t=\|Au\|>0\), set \(e=Au/t\) and
\(v=g^{-1}Tu=u+te\). Fix a closed \(Y\subset Z\) of finite
codimension in \(Z\) and \(\eta>0\). Since \(X/Y\) is finite
dimensional, color \(RB_X\) by a finite partition of its quotient
image into sets of diameter less than \(\eta\). Take a same-colored
difference \(h\) in~\eqref{eq:colour-drop} for direction \(-e\).
Choose \(y\in Y\) with \(\|h-y\|<\eta\). Then \(\|y\|\le2+\eta\)
and
\[
 \begin{aligned}
 \|h+sv\|&\le\|g^{-1}T(y+su)\|+\|Ay\|+\eta\\
         &\le L\|h+su\|+(2+\eta)\|A|_Y\|+(1+L)\eta .
 \end{aligned}
\]
Apply Lemma~\ref{lem:drop-bound} with the last two terms as the
error and let \(\eta\downarrow0\). This gives
\[
       (2+s)(L-1)_++2\|A|_Y\|\ge\frac{sd}{2\tau}\|Au\|,
\]
which also holds for \(Au=0\). Take the infimum over \(Y\) and
the supremum over \(u\), then divide by \(2+s\) and use
\(2/(2+s)\le1\) and \(gA=T-gJ_Z\).
\end{proof}

For \(Z=X\), \(g=I\) and \(\|T\|\le1\), Theorem~\ref{thm:D}
and~\eqref{eq:essential} give \(\|I-T\|_{\ess}\ge c_X\|I-T\|\).
Xiang~\cite[Theorem~1.1]{xiang} obtained this estimate for stable
almost transitive real spaces. Here no stability assumption is needed.
In a Hilbert space, taking \(T=I-P\) for a rank-one orthogonal
projection \(P\) rules out a positive constant.

\begin{corollary}\label{cor:compact}
Suppose that \(X\) is asymptotically transitive and is not a
Hilbert space. If \(T\in\B(X)\), \(\|T\|\le1\) and \(I-T\) is compact,
then \(T=I\). In particular,
a surjective linear isometry fixing a subspace of finite codimension
pointwise is the identity. Moreover,
\begin{equation}\label{eq:compact}
          \|g+K\|\ge1+c_X\|K\|\qquad(g\in G,\ K\in\K(X)).
\end{equation}
The quotient map \(\pi:\B(X)\to\B(X)/\K(X)\) restricts to a
bi-Lipschitz group embedding on \(G\), with
\[
       c_X\|U-V\|\le\|\pi(U)-\pi(V)\|\le\|U-V\|
                  \qquad(U,V\in G).
\]
\end{corollary}

\begin{proof}
For \(K\ne0\), taking \(T=g+K\) in Theorem~\ref{thm:D} gives
\((\|g+K\|-1)_+\ge c_X\|K\|>0\) since \(\ell(K)=0\).
This proves~\eqref{eq:compact}, with equality for \(K=0\).
The first two assertions follow with \(g=I\),
as any isometry fixing a finite-codimensional subspace differs
from \(I\) by a finite-rank operator. Apply the theorem to
\(T=U,\ g=V\) and use~\eqref{eq:essential} for the group estimate.
\end{proof}

Thus the isometry assertion in~\cite[Problem~5.4]{cfr} follows
from the estimate for arbitrary compact perturbations.

\subsection{Strictly singular differences and the renorming problem}

Write \(\mathcal S(X)\) for the closed ideal of strictly singular
operators, those bounded below on no infinite-dimensional subspace.
The ideal and the commutativity of the quotient are unchanged
under equivalent norms. This allows us to test a proposed
renorming using the operators in the original norm.

\begin{theorem}\label{thm:noncomm}
If an infinite-dimensional real or complex Banach space admits an
equivalent almost transitive norm, then \(\B(X)/\mathcal S(X)\)
is noncommutative.
\end{theorem}

The key is that for an almost transitive non-Hilbert norm
the isometry group embeds in this quotient.

We use the ideal property over both fields also for operators
between different spaces. Indeed, given \(\eps>0\), in any infinite-dimensional
closed subspace a strictly singular \(A\) admits a normalized
basic sequence \((x_j)\) of basis constant at most two with
\(\sum_j\|Ax_j\|<\eps/4\). At each step take the next vector in
the common kernel of finite sets of functionals norming the
preceding spans within a factor of two. The coefficient functionals
have norm at most four, so \(\|A|_{[x_j]}\|<\eps\).
Applying this twice proves additivity. Stability under composition
follows directly from the definition.

\begin{proposition}\label{prop:ss-injective}
Suppose that \(X\) is asymptotically transitive and is not a Hilbert space.
If \(U,V\in G\) and \(U-V\) is strictly singular, then \(U=V\).
\end{proposition}

\begin{proof}
Put \(S=V^{-1}U\). Since \(S-I=V^{-1}(U-V)\) is strictly singular,
so is \(S^k-I\) for every integer \(k\), by the ideal property and
\(S^{-1}-I=-S^{-1}(S-I)\). Strictly singular operators are
inessential, that is, \(I-BA\) is Fredholm for every \(B\in\B(X)\)
when \(A\) is strictly singular (see~\cite[\S3.2]{fr}).
Thus the bounded group \(\{S^k:k\in\mathbb Z\}\) consists of
inessential perturbations of the identity. By
Ferenczi and Rosendal~\cite[Theorem~3.4]{fr}, \(S-I\) belongs to
the norm closure of the finite-rank operators, hence is compact.
Their theorem applies over either field without separability.
Corollary~\ref{cor:compact} gives \(S=I\).
\end{proof}

\begin{proof}[Proof of Theorem~\ref{thm:noncomm}]
Work in the almost transitive norm. If \(X\) is a Hilbert space, write
\(X=H\oplus_2 H\) with \(H\) infinite dimensional. Take the flip
\(U\) and \(V=\operatorname{diag}(I,-I)\). Then \(UV-VU=2UV\)
is invertible and hence is not strictly singular.

Suppose now that \(X\) is not a Hilbert space and that the quotient
is commutative. Almost transitivity implies asymptotic transitivity.
Proposition~\ref{prop:ss-injective} applied to \(UV,VU\) shows that
all elements of \(G\) commute. The norm-closed linear span
\(\mathcal A\) of \(G\) would be a commutative unital Banach algebra.
For \(B\in\mathcal A\), \(\|BUx\|=\|UBx\|=\|Bx\|\) for every \(U\in G\).
Density of each orbit gives
\[
                       \|Bx\|=\|B\|\|x\|\qquad(x\in X).
\]
For \(B\ne0\) the range is closed, nonzero and \(G\)-invariant, hence
all of \(X\). Thus \(B/\|B\|\in G\) and \(B^{-1}\in\mathcal A\).

We have obtained a commutative Banach division algebra.
It has dimension one over the complex field by Gelfand--Mazur,
and at most two over the real field. For the latter assertion, take
a spectral value \(\lambda\) of \(B\) in the complexification. The
real element \(B^2-2\operatorname{Re}(\lambda)B+|\lambda|^2 I\)
is noninvertible there and must vanish. A nonscalar element therefore
generates a copy of \(\C\). Every such quadratic splits over
this copy and the algebra has no zero divisors, so every element
belongs to it. In either field, for \(e\in S_X\) the space
\(\mathcal A e\) is finite-dimensional and contains the dense orbit
in the unit sphere, a contradiction.
\end{proof}

A norm is \emph{convex-transitive} if the closed convex hull of
every orbit in \(S_X\) is \(B_X\). On a space with the
Radon--Nikodym property this implies almost transitivity
\cite[Corollary~6.9]{brp}. Thus an infinite-dimensional reflexive
space \(X\) with
commutative \(\B(X)/\mathcal S(X)\) admits no equivalent
convex-transitive norm by Theorem~\ref{thm:noncomm}, since
reflexivity is preserved under renorming and implies the
Radon--Nikodym property.

\subsection{Equivalent norms on asymptotically Hilbertian spaces}

The preceding argument uses dense orbits. For asymptotic
transitivity we return to the weak operator argument of
Section~\ref{sec:copies}.

Write \(d(E,F)\) for the Banach--Mazur distance between two
finite-dimensional spaces of the same dimension. A space \(X\) is
\emph{asymptotically Hilbertian} if there is a constant \(B<\infty\)
such that for every \(n\ge1\) some closed subspace \(Y_n\subset X\)
of finite codimension satisfies
\[
       d(F,\ell_2^n)\le B\qquad(F\subset Y_n,\ \dim F=n).
\]
Every weak Hilbert space is asymptotically Hilbertian, and every
asymptotically Hilbertian space is superreflexive~\cite[p.~1987]{js}.
For the latter implication in the complex case one can apply the
real result to \(X_{\R}\). Each real \(n\)-dimensional subspace
of \(Y_n\) lies in a complex \(n\)-dimensional subspace of \(Y_n\),
and the realification of a complex Hilbert norm is Hilbertian.

\begin{theorem}\label{thm:classification}
Let \(X\) be an infinite-dimensional real or complex asymptotically
Hilbertian Banach space. The following are equivalent.
\begin{itemize}
\item[\rm (i)] \(X\) is linearly isomorphic to a Hilbert space.
\item[\rm (ii)] \(X\) admits an equivalent asymptotically transitive norm.
\item[\rm (iii)] \(X\) admits an equivalent almost transitive norm.
\item[\rm (iv)] \(X\) admits an equivalent convex-transitive norm.
\end{itemize}
\end{theorem}

\begin{proof}
Assume \({\rm (ii)}\) and work in the new norm. The same subspaces
\(Y_n\) work with the original bound multiplied by the distortion of
the identity between the two norms. Denote the resulting bound by
\(B\). Fix an \(n\)-dimensional \(E\subset X\) and any closed
finite-codimensional \(Y\subset X\). Take a finite-rank projection
\(P\) with kernel \(Y\). Let \(G_j\) consist of the automorphisms
\(U\) with \(\max\{\|U\|,\|U^{-1}\|\}\le1+1/j\).
Then \(G_kG_k\subset G_j\) for \(k\) large, and \(G_jx\) contains
\(\|x\|S_X\), whose weak closure contains zero.
By reflexivity and Lemma~\ref{lem:wot-zero}, zero lies in the
weak operator closure of each \(G_j\). Since \(E,PX\) are finite
dimensional, choose \(U_j\in G_j\) with \(\|PU_j|_E\|<1/j\).
For \(V_j=(I-P)U_j|_E\) we have \(V_j E\subset Y\) and
\(\|V_jx\|\to\|x\|\) uniformly on \(B_E\). Hence \(d(E,V_jE)\to1\).
Thus the supremum of \(d(E,\ell_2^n)\) over all such \(E\) is unchanged
if we restrict to \(E\subset Y\). Taking \(Y=Y_n\) gives
\(d(E,\ell_2^n)\le B\) for every \(E\).

On each finite-dimensional \(E\subset X\) choose an inner product
whose norm satisfies \(\|x\|\le |x|_E\le(B+1)\|x\|\) for \(x\in E\).
Order these subspaces by inclusion and take an ultrafilter containing
all tails. For each \(x,y\in X\) the inner products of \(x,y\) are
eventually defined and bounded. Their limits along the ultrafilter
give an inner product on \(X\) with the same norm bounds. This proves
\({\rm (i)}\).

An isomorphism onto a Hilbert space gives an equivalent transitive
norm, proving \({\rm (i)}\Rightarrow{\rm (iii)}\). Almost transitivity
implies both \({\rm (ii)}\) and \({\rm (iv)}\). Finally, reflexivity
gives \({\rm (iv)}\Rightarrow{\rm (iii)}\) by
\cite[Corollary~6.9]{brp}.
\end{proof}

Here \({\rm (i)}\) concerns linear isomorphism. Whether a particular
almost transitive norm on such a space is induced by an inner
product is a separate question. The classification applies to
each infinite-dimensional closed subspace \(Z\subset X\), since
\(Z\cap Y_n\) has finite codimension in \(Z\) and satisfies the
same bound.

\subsection{Operators on subspaces of spaces with a basis tight by support}
\label{sec:hereditary}

Problem~5.11 in~\cite{cfr} asks, in particular, for a weak Hilbert
space admitting no equivalent almost transitive norm. Can the
obstruction persist on every infinite-dimensional closed subspace?

Recall that \(X\) is a weak Hilbert space if there are constants
\(\theta>0\) and \(C<\infty\) such that every finite-dimensional
subspace \(E\subset X\) contains a subspace \(F\) with
\(\dim F\ge\theta\dim E\) at Banach--Mazur distance at most \(C\)
from \(\ell_2^{\dim F}\) and admitting a projection from \(X\)
onto \(F\) of norm at most \(C\).

\begin{theorem}\label{thm:hereditary}
Let \(\mathfrak X_{wh}\) be the real weak Hilbert space of Argyros,
Beanland and Raikoftsalis~\cite{abr,abrfull}. No infinite-dimensional
closed subspace of \(\mathfrak X_{wh}\) or of its standard
complexification admits an equivalent asymptotically transitive,
almost transitive or convex-transitive norm.
\end{theorem}

On \(\mathfrak X_{wh}\) every operator is diagonal modulo strictly singular
operators \cite[Proposition~7.6]{abrfull}. Since diagonal operators
commute, \(\B(\mathfrak X_{wh})/\mathcal S(\mathfrak X_{wh})\)
is commutative. For a general closed subspace
\(Y\) we cannot assume that its operators extend to \(\mathfrak X_{wh}\).
Given two operators on \(Y\) and an infinite-dimensional closed
\(Z\subset Y\), we shall find an infinite-dimensional closed
\(W\subset Z\) on which each operator differs from a scalar multiple
of the inclusion \(W\hookrightarrow Y\) by a compact operator.

A Schauder basis is \emph{tight by support} if no two
infinite-dimensional closed subspaces with disjoint coordinate
supports are isomorphic. We write \([u_j]\) for the closed linear
span of a sequence. It is a block subspace if the \(u_j\) are nonzero
finitely supported vectors with successive supports. For operators
from a block subspace into \(X\), Manoussakis and
Pelczar-Barwacz~\cite[Theorem~1.5 of the preprint]{mpb} proved
that on a further block subspace the operator is a scalar multiple
of the inclusion modulo strictly singular operators.
We give a direct argument for arbitrary closed
subspaces, with compact remainders on a common subspace.

\begin{theorem}\label{thm:tight}
Suppose \(X\) has a basis tight by support and let \(Y\subset X\)
be an infinite-dimensional closed subspace. For any finite family
\(R_1,\ldots,R_m\in\B(Y)\), every infinite-dimensional closed
\(Z\subset Y\) contains an infinite-dimensional closed \(W\) on
which each \(R_j-\lambda_j I_Y\) is compact as a map into \(Y\)
for suitable \(\lambda_j\in\F\). Consequently,
\(\B(Y)/\mathcal S(Y)\) is commutative and \(Y\) admits no
equivalent almost transitive norm.
\end{theorem}

We first truncate vectors and their images on common intervals.

\begin{lemma}\label{lem:paired-blocks}
Let \(X\) have a \(1\)-unconditional basis, let \(Z\subset X\) be
closed and infinite dimensional, and let \(R:Z\to X\) be a bounded
operator. There are normalized successive blocks \(u_j\), an
isomorphism \(U:V=[u_j]\to U(V)\subset Z\) and a bounded
\(T:V\to X\) such that \(U-J_V\) and \(T-RU\) are compact.
On the \(j\)-th block interval, \(u_j\) is the normalized
truncation of \(Uu_j\) and \(v_j=Tu_j\) is the truncation of
\(RUu_j\). If \(R\) is bounded below we can require \(v_j\ne0\)
for all \(j\).
\end{lemma}

\begin{proof}
Write \(P_m\) for the projection onto the first \(m\) coordinates, with \(P_0=0\).
Choose \(0=m_0<m_1<\cdots\) and \(z_j\in S_Z\) with
\(P_{m_{j-1}}z_j=P_{m_{j-1}}Rz_j=0\). These are finitely many
linear constraints. Taking \(m_j\) sufficiently large after choosing
\(z_j\), we obtain
\[
 u_j=P_{m_j}z_j/\|P_{m_j}z_j\|,\qquad v_j=P_{m_j}Rz_j,\qquad
 \sum_j(\|u_j-z_j\|+\|v_j-Rz_j\|)<1/2 .
\]
On \(V=[u_j]\) the coefficient functionals now have norm one.
Hence \(Uu_j=z_j\) defines an isomorphism onto a subspace of \(Z\),
and \(Tu_j=v_j\) defines a bounded operator into \(X\). Both
\(U-J_V\) and \(T-RU\) are compact as maps into \(X\), being
absolutely convergent sums of rank-one maps.
If \(R\) is bounded below, choose each truncation error smaller
than half the lower bound as well.
\end{proof}

\begin{proof}[Proof of Theorem~\ref{thm:tight}]
The basis is unconditional. Indeed, let \(K\) be its basis constant
and write \(P_A\) for coordinate restriction to \(A\). If the finite
coordinate projections were unbounded, they would be unbounded on
every tail. We could then choose successive blocks \(x_j\) and sets
\(A_j\) in their supports with
\[
       \|P_{A_j}x_j\|=1,\qquad \sum_j\|x_j\|<1/(4K).
\]
The coefficient functionals of the normalized blocks \(P_{A_j}x_j\)
have norms at most \(2K\), by taking differences of partial sums.
Thus the map \(P_{A_j}x_j\mapsto P_{A_j}x_j-x_j\) differs from the
inclusion by less than \(1/2\) in norm, giving isomorphic subspaces
with disjoint supports. We may therefore pass to the equivalent
norm obtained by taking the supremum over all coordinate multipliers
of modulus at most one. In this norm each such multiplier has
norm at most one.

For \(R\in\B(Y)\) apply Lemma~\ref{lem:paired-blocks} to \(R|_Z\).
We can work on \(V\) with \(T\) in place of \(R\). We first
discard coordinates on which the ratios of the entries of \(v_j\)
to those of \(u_j\) are too large.

Fix \(M>2\|T\|\) and let \(D\) consist of the coordinates \(i\)
for which \(|v_j(i)|>M|u_j(i)|\) for some \(j\). Since the pairs
\(u_j,v_j\) occupy successive intervals,
\[
          \|P_D x\|\le M^{-1}\|Tx\|\le\tfrac12\|x\|
                              \qquad(x\in V).
\]
On \(D^c\) we have \((Tx)(i)=d_i x(i)\) for all \(x\in V\), where
\(d_i=v_j(i)/u_j(i)\) when \(u_j(i)\ne0\) and \(d_i=0\) if all
\(u_j(i)\) vanish. Thus \(|d_i|\le M\).

Given \(\eta>0\), partition \(D^c\) into finitely many sets on
each of which the \(d_i\) have diameter at most \(\eta\). Since
\(P_{D^c}|_V\) is bounded below and strictly singular operators
form an ideal, for some part \(A\) the map \(P_A\) is bounded
below on an infinite-dimensional closed \(H\subset V\). Choose
\(\mu\) among the \(d_i\) on \(A\). On \(H\) the map
\(P_{A^c}(T-\mu J_V)\) is strictly singular. Otherwise, on a
further infinite-dimensional closed subspace it and \(P_A\) would both
be bounded below, giving isomorphic ranges with disjoint supports.
Every tail of \(V\) meets \(H\) in infinite dimension, so it
contains a unit vector \(x\in H\) with
\(\|P_{A^c}(Tx-\mu x)\|<\eta\). Since
\(\|P_A(T-\mu J_V)\|\le\eta\), we have \(\|Tx-\mu x\|<2\eta\).

Take \(\eta=2^{-j}\) and approximate \(x\) within
\(\eta/(1+\|T\|+M)\) by a normalized finite sum in the same tail.
Choosing the next tail after the support of this sum gives successive
unit blocks \(w_j\) of \((u_i)\) and scalars \(|\mu_j|\le M\) with
\(\|Tw_j-\mu_j w_j\|<3\cdot2^{-j}\). Pass to a subsequence for
which \(\sum_j|\mu_j-\lambda|<\infty\) for some \(\lambda\).
Then \(\sum_j\|Tw_j-\lambda w_j\|<\infty\), so \(T-\lambda J_V\)
is compact on \(V_0=[w_j]\) by the same rank-one argument. On \(V_0\),
\[
 (R-\lambda I_Y)U=(RU-T)+(T-\lambda J_V)-\lambda(U-J_V)
\]
is compact as a map into \(X\), hence also into the closed subspace
\(Y\). Composing with the inverse of \(U|_{V_0}\) gives the assertion
on \(U(V_0)\subset Z\). Iteration proves the assertion for a finite
family, since compactness persists under restriction.

Now take \(A,B\in\B(Y)\). If \(AB-BA\) were bounded below on an
infinite-dimensional closed \(Z\subset Y\), take a common
infinite-dimensional closed \(W\subset Z\) on which both
\(A-\lambda I\) and \(B-\mu I\) are compact as maps to \(Y\).
By the ideal property,
\[
 (AB-BA)|_W=(A-\lambda I)(B-\mu I)|_W
                  -(B-\mu I)(A-\lambda I)|_W
\]
is compact, a contradiction. Thus \(\B(Y)/\mathcal S(Y)\) is
commutative. By Theorem~\ref{thm:noncomm} and its consequence
for reflexive spaces, \(Y\) admits no almost transitive renorming
and, if reflexive, no convex-transitive renorming either.
\end{proof}

\subsection{Complexification of the weak Hilbert example}

To pass to complex subspaces we transfer the weak Hilbert
property and the absence of infinite-dimensional Hilbert subspaces.
We use the complexification norm
from Section~\ref{sec:local}. Both coordinate maps \(X_{\C}\to X\)
are real-linear contractions.

\begin{lemma}\label{lem:wh-complex}
If \(X\) is a real weak Hilbert space, then \(X_{\C}\) is a
complex weak Hilbert space. For any real Banach space \(X\), if
\(X_{\C}\) contains an infinite-dimensional closed complex subspace
isomorphic to a Hilbert space, then \(X\) contains such a real
subspace.
\end{lemma}

\begin{proof}
Motivated by the proportional uniform approximation criterion of Johnson
and Pisier~\cite[Main Theorem]{jp}, we give a direct argument.

Let \(E\subset X_{\C}\) have complex dimension \(n\ge1\), and let
\(\theta,C\) be the weak Hilbert constants of \(X\). Apply the definition
to \(\operatorname{Re}E\) to obtain \(F\), and then to
\(\operatorname{Im}E_1\) to obtain \(G\), where
\(E_1=\{z\in E:\operatorname{Re}z\in F\}\). For a zero image take
the zero subspace. Each restriction retains the kernel of the coordinate map, so
\[
 W=\{z\in E_1:\operatorname{Im}z\in G\},\qquad
 k=\dim_{\R}W\ge\theta\dim_{\R}E_1\ge2\theta^2 n .
\]
Equip \(F\) and \(G\) with Euclidean norms satisfying
\(\|x\|\le |x|\le C\|x\|\), increasing \(C\) if necessary.
Give \(F+iG\) the real Hilbert sum norm. For the projections
\(P_F,P_G\) supplied by the definition, put
\(Pz=P_F\operatorname{Re}z+iP_G\operatorname{Im}z\).
Then \(|Pz|\le\sqrt2 C^2\|z\|\) and \(\|w\|\le\sqrt2|w|\) on \(F+iG\).
Choose a surjective Euclidean isometry \(B:\ell_2^k(\R)\to W\).
With \(Q_W\) the orthogonal projection of \(F+iG\) onto \(W\), put
\(A=B^{-1}Q_WP\). Thus \(AB=I\) and \(\|A\|\|B\|\le2C^2\).

Define complex-linear maps \(U:\ell_2^k(\C)\to E\) and
\(V:X_{\C}\to\ell_2^k(\C)\) by
\[
       U(a+ib)=Ba+iBb,\qquad Vz=Az-iA(iz).
\]
We have \(\|U\|\|V\|\le M=4C^2\). On real vectors the real part
of \(VU\) is \(AB=I\), so \(k=\operatorname{Re}\tr(VU)\le\sum_j s_j(VU)\),
where the \(s_j\) are singular values. Since each is at most \(M\),
at least \(k/(2M)\) are at least \(1/2\). Let \(H\) be the span of
the corresponding right singular vectors and \(Q\) the orthogonal
projection onto \(VU(H)\). Then \(U(H)\subset E\) has complex dimension
at least \(\theta^2 n/M\), and \(U|_H\) has distortion at most \(2M\).
The operator \(U((VU)|_H)^{-1}QV\) projects onto \(U(H)\) with norm
at most \(2M\), proving the first assertion.

For the second, let \(H\subset X_{\C}\) be the given subspace.
Then \(H_{\R}\) is isomorphic to a real Hilbert space.
If both coordinate maps \(P,Q\colon H_{\R}\to X\) were strictly
singular over \(\R\), so would be their sum after composition with
the real embeddings \(x\mapsto x\) and \(y\mapsto iy\), respectively.
But \(h\mapsto Ph+iQh\) is the isometric inclusion.
Hence one coordinate is bounded below on an infinite-dimensional
closed real subspace of \(H_{\R}\). Its image is a closed subspace
of \(X\) isomorphic to a real Hilbert space.
\end{proof}

\begin{proof}[Proof of Theorem~\ref{thm:hereditary}]
Argyros, Beanland and Raikoftsalis proved that \(\mathfrak X_{wh}\)
is a weak Hilbert space \cite[Proposition~4.10]{abrfull} with
an unconditional basis tight by support
\cite[p.~1293]{abr}, \cite[p.~4988, item~(6)]{abrfull}.
To see how the block result gives the assertion for arbitrary
disjoint supports, use an equivalent \(1\)-unconditional norm.
Suppose \(R\) were an isomorphism between two disjointly supported
infinite-dimensional closed subspaces. In Lemma~\ref{lem:paired-blocks}
the \(u_j\) and \(v_j\) retain the disjoint supports of the two
subspaces and all \(v_j\) are nonzero. By
\cite[Proposition~7.9]{abrfull} the map \(T:[u_j]\to[v_j]\) is
strictly singular. Since \(T-RU\) is compact into
\(\mathfrak X_{wh}\), \(RU\) is strictly singular as well,
contradicting its lower bound.

By Theorem~\ref{thm:tight} no infinite-dimensional closed subspace
of \(\mathfrak X_{wh}\) admits an equivalent almost transitive
norm, so none is isomorphic to a Hilbert space. By
Lemma~\ref{lem:wh-complex}, \((\mathfrak X_{wh})_{\C}\) is also
a weak Hilbert space and contains no such subspace. All infinite-dimensional
closed subspaces of either space are asymptotically Hilbertian, so
Theorem~\ref{thm:classification} excludes all three renormings.
\end{proof}

\section{Examples at the limit of the power criterion}\label{sec:question}

In the problem of Section~\ref{sec:intro}, a power bound at every
tolerance gives uniform bounds in dimension
(Theorem~\ref{thm:global}). Does \(\RR_n(X,\delta)=o(n)\) at every
\(\delta>0\) suffice? We give examples attaining the order
in~\eqref{eq:critical}, first in one direction and then in every
direction (Proposition~\ref{prop:sharp-type}).

Put \(L_n=1+\log n\). We use the same Orlicz sequence space
\(Y=\ell_M\) in both constructions, with

\[
 M(0)=0,\qquad
 M(t)=\begin{cases}
 t^2 A(t),\quad A(t)=1+\tfrac12\log(1/t),&0<t\le1,\\
 t^{3/2},&t>1.
 \end{cases}
\]
Write \(\rho(x)=\sum_i M(|x_i|)\) and
\(\|x\|_Y=\inf\{b>0:\rho(x/b)\le1\}\).
The function \(M\) is strictly convex and continuously differentiable.
Since \(M(t)/t^2\) is nonincreasing, \(M(2t)\le4M(t)\).
Thus \(s\mapsto\rho(sx)\) is continuous by dominated convergence
and \(\rho(x)=1\) on \(S_Y\). In particular
\(\|x\|_2\le\|x\|_Y\), and \(\rho(x)\le\|x\|_Y\) on \(B_Y\).

\subsection{A fixed direction}

Adjoin one scalar coordinate to \(Y\) and set
\[
 X=\F\oplus Y,\qquad
 \|(s,x)\|_X=\max\{\|x\|_Y,\,2\sup_i|s+x_i|\},\qquad e=(1/2,0).
\]
This is an equivalent direct sum norm since \(x_i\to0\).
For each coordinate vector \(e_i\) of \(Y\), translation by \(-e\)
reduces the norm of \((0,e_i)\) from two to one. The question is
how many independent conditions on a section are needed to prevent
a decrease of this size.

\begin{theorem}\label{thm:sharp-example}
The space \(X\) above is superreflexive, \(p_X=q_X=2\), and
\[
 c_\delta\,n/L_n\le R_n(e,\delta)
       \le\RR_n(X,\delta)\le C_\delta\,n/L_n
       \qquad(0<\delta<1,\ n\ge1)
\]
with positive constants depending only on \(\delta\).
For \(\delta\ge1\) one has \(\RR_n(X,\delta)=1\).
In particular, the best factor in direction \(e\) on a subspace of
finite codimension is two. The norm is not asymptotically transitive.
\end{theorem}

For the upper bound we control both terms in the maximum defining
the norm. Only the estimate on the largest coordinate requires
a number of conditions growing with \(n\).

\begin{lemma}\label{lem:orlicz-section}
Let \(F\subset Y\) have dimension at most \(n\). Given \(z\in B_Y\)
and \(\delta>0\), there is a subspace \(L\subset F\) of codimension
at most \(C_\delta n/L_n\) in \(F\) such that every \(x\in L\cap S_Y\)
satisfies
\[
 \|x+tz\|_Y\ge (1+\delta)^{-1}\quad(|t|\le2),
                   \qquad \|x\|_\infty\le1/4 .
\]
\end{lemma}

\begin{proof}
For the first assertion choose \(0<\tau<1\) and impose
\[
 x_i=0\quad (|z_i|>\tau),\qquad
 \sum_{z_i\ne0} x_i\overline{z_i}\frac{M'(|z_i|)}{|z_i|}=0 .
\]
There are at most \(1+1/M(\tau)\) equations. The functional is
bounded since convexity and \(aM'(a)\le2M(a)\) give
\(bM'(a)\le M(a)+M(b)\) for \(a,b\ge0\).
For \(x\in S_Y\) satisfying these equations, use the real tangent
inequality for \(w\mapsto M(|w|)\) on \(\F\). At \(x_i\ne0\) the
linear term for the increment \(tz_i\) is
\(\operatorname{Re}(tz_i\overline{x_i})M'(|x_i|)/|x_i|\), and at
zero it vanishes. Subtract the real part of the product of \(t\)
and the conjugate of the vanishing sum. Since \(M'(a)=a(2A(a)-1/2)\)
for \(0<a\le1\), this gives
\[
 \rho(x+tz)\ge1-|t|\sum_{x_i z_i\ne0}
                     |x_i z_i|\left|\log\frac{|x_i|}{|z_i|}\right|.
\]
For \(H\ge3\), terms with \(|x_i|/|z_i|\ge H\) sum to at most
\((\log H)/H\) since \(\sum_i|x_i|^2\le1\). The remaining sum
is at most \(\sup_{0<r\le H}r|\log r|/A(\tau)\), since
\(\sum_{0<|z_i|\le\tau}|z_i|^2\le1/A(\tau)\).
Taking \(H\) large and then \(\tau\) small in terms of \(\delta\)
gives \(\rho(x+tz)\ge(1+\delta)^{-1}\), hence
\(\|x+tz\|_Y\ge(1+\delta)^{-1}\), for \(|t|\le2\).

For the second assertion it suffices to treat large \(n\), since
we can always take \(L=\{0\}\) in bounded dimensions.
For the orthogonal projection
\(P\) onto \(F\) in \(\ell_2\), the set \(I=\{i:\|Pe_i\|_2>1/4\}\)
has at most \(16n\) elements by the trace identity. Outside \(I\),
\(|x_i|\le\|x\|_2/4\) on \(F\).

Use the polynomial graphs of DeVore~\cite[Section~3]{devore} over
a finite field of order \(q=2^k\),
with \(k\) the least positive integer such that
\(2^k\ge64\sqrt{n/\log n}\).
Since \(q^3\ge16n\) for large \(n\), choose distinct polynomials \(P_i\),
\(i\in I\), of degree at most two over \(\mathbb F_q\).
Let \(a_i\in\R^{q^2}\subseteq\F^{q^2}\) be the indicator of the graph of \(P_i\)
divided by \(\sqrt q\). These are unit vectors with pairwise
inner products at most \(2/q\), since two graphs meet at most twice.
Impose \(\sum_{i\in I}x_i a_i=0\), at most \(q^2=O(n/L_n)\)
equations over \(\F\). For any solution \(x\in F\cap S_Y\), pad
\((|x_i|)_{i\in I}\)
with zeros to length \(16n\). Jensen's inequality and \(\rho(x)=1\)
give
\[
 \sum_{i\in I}|x_i|\le16n M^{-1}(1/(16n))\le8\sqrt{n/\log n},
\]
since \(M(1/(2\sqrt{n\log n}))\ge1/(16n)\).
Taking inner products with \(a_i\) gives
\(|x_i|\le(2/q)\sum_{j\in I}|x_j|\le1/4\) for \(i\in I\).
The common kernel of the two families of equations in \(F\) has
the asserted codimension bound.
\end{proof}

\begin{proof}[Proof of Theorem~\ref{thm:sharp-example}]
For \(n\ge2\) put \(B=2\sqrt{L_n}\). For any Euclidean unit
vector \(x\) supported on at most \(n\) coordinates,
\(\sum_{x_i\ne0}|x_i|^2\log(1/|x_i|)\le\tfrac12\log n\) by Jensen's
inequality with weights \(|x_i|^2\). Hence
\[
       \rho(x/B)\le B^{-2}(1+\tfrac12\log B+\tfrac14\log n)\le1.
\]
Thus \(H:\ell_2^{n-1}\to X\), \(Hx=(0,x)\), has norm at most \(B\).
Since \(\|He_i\|_X=2\) and \(\|He_i-e\|_X=1\),
Lemma~\ref{lem:rank} on \(\F e+H\F^{n-1}\) gives
\(R_n(e,\delta)\ge(n-1)((1-\delta)/((2+\delta)B))^2\)
for \(0<\delta<1\). Also \(R_1=1\).

In an \(n\)-dimensional section through \(u=(s,z)\in S_X\), take
\(F\) to be the subspace with scalar coordinate zero, identified with
a subspace of \(Y\). Apply Lemma~\ref{lem:orlicz-section}
to \(F\) and \(z\). For \(x\in L\cap S_Y\) we have \(\|(0,x)\|_X=1\) and
\(\|(0,x)+tu\|_X\ge\|x+tz\|_Y\ge(1+\delta)^{-1}\) for \(|t|\le2\).
For \(|t|>2\) use the reverse triangle inequality. Homogeneity
gives admissibility, and the scalar coordinate costs at most one
additional equation.
For \(\delta\ge1\) the kernel of a norming
functional for \(u\) suffices, since \(|t|\le\|y+tu\|\) there.

By Proposition~\ref{prop:exactrank}, \(\kappa_\infty(e)=2\) in
the notation of Section~\ref{sec:nonlinear}. Deleting \(x_1\) is
contractive since \(\sup_{i\ge2}|s+x_i|\ge|s|\).
Thus \(R_n((0,e_1/2),\delta)=1\) for all \(n,\delta\), ruling out
asymptotic transitivity by Lemma~\ref{lem:direction}.
Theorem~\ref{thm:super} gives superreflexivity and \(p_X=q_X=2\).
\end{proof}

\subsection{A common order of growth in every direction}

In \(X\) the two directions \(e\) and \((0,e_1/2)\) have quite
different behavior. We now replace the extra scalar coordinate
by a family of functionals on \(Y\) so that every unit vector
shortens infinitely many coordinate vectors.

\begin{corollary}\label{cor:all-directions}
The space \(Y\) admits an equivalent norm \(\|\cdot\|_Z\) such that
\[
 c\,n/L_n\le R_n(u,\delta)\le C_\delta\,n/L_n
       \qquad(u\in S_Z,\ n\ge1,\ 0<\delta\le1/48)
\]
with \(c>0\) absolute. The upper bound holds for every \(\delta>0\).
This norm is not asymptotically transitive.
\end{corollary}

\begin{proof}
Take countable dense subsets of the dual unit balls on the initial
coordinate sections of \(Y\) and extend by zero. The resulting family
in \(B_{Y^*}\) approximates the value \(\|u\|_Y\) at each \(u\in Y\)
by norming the initial truncations, which converge in \(Y\) by
doubling. Include both signs and zero. List each functional
infinitely often in a sequence \((f_i)\) with
\(\operatorname{supp}f_i\subset\{1,\ldots,i-1\}\), inserting zeros
until each support fits. Define
\[
       \|x\|_Z=\max\{\|x\|_Y,\,2\sup_i|x_i+f_i(x)/4|\}.
\]
Then \(\|x\|_Y\le\|x\|_Z\le(5/2)\|x\|_Y\), with equality on the
left when \(\|x\|_\infty\le\|x\|_Y/4\). For \(u\in S_Z\) apply
Lemma~\ref{lem:orlicz-section} with \(z=u\). On \(L\) the two
norms agree, while \(\|x+tu\|_Z\ge\|x+tu\|_Y\). This gives the
upper bound for \(|t|\le2\) on \(L\cap S_Y\), and for larger
\(|t|\) we use the reverse triangle inequality in \(Z\).

For \(u\in S_Z\) we have \(\|u\|_Y\ge2/5\), so infinitely many
\(i\) satisfy \(|f_i(u)-\|u\|_Y|\le1/15\) and \(|u_i|\le1/24\).
Then \(\|e_i\|_Z=2\) and \(\|e_i-u/2\|_Z\le2-1/24\).
Indeed the latter \(Y\)-norm is at most \(3/2\), and the \(i\)-th
term in the supremum including the factor two satisfies
\[
 |2-u_i-f_i(u)/4|
 \le 2-\|u\|_Y/4+1/24+1/60\le 2-1/24 .
\]
The other terms are at most one by the triangle inequality.
For \(n\ge2\) choose \(n-1\) such coordinates omitting a fixed
nonzero coordinate of \(u\). On the \(n\)-dimensional section they
span with \(u\), apply Lemma~\ref{lem:rank} with the coordinate
embedding of norm at most \(5\sqrt{L_n}\) by the estimate
for vectors on at most \(n\) coordinates in the proof of
Theorem~\ref{thm:sharp-example}
and gap \(2-(1+\delta)(2-1/24)\ge1/1152\).

Finally, let \(v=e_1/2\pm e_2/4\). We have \(\|v\|_Y\le3/4\).
Since \(f_1=0\), the first term \(2|v_1+f_1(v)/4|\) equals one,
and all the others are at most \(2(1/4+3/16)<1\).
Thus \(\|v\|_Z=1\). Choose
\(w\in S_Y\) of finite support \(J\) with \(\|w\|_\infty<1/4\),
for instance by normalizing the sum of 25 coordinate vectors.
Then \(\|w\|_Z=1\). If automorphisms \(U_j\) sent \(e_1/2\) to
\(w\) with both norm bounds at most \(b_j=1+1/j\), then
\(h_j=U_j(e_2/4)\) would satisfy \(\rho((w\pm h_j)/b_j)\le1\).
Average and subtract \(\rho(w/b_j)\to1\). The nonnegative
coordinatewise convexity gaps sum to a quantity tending to zero.
On \(J\), strict convexity of \(v\mapsto M(|v|)\) on the real
space underlying \(\F\) and boundedness force \((h_j)_i\to0\).
Off \(J\) the gaps sum to \(\sum_{i\notin J}M(|(h_j)_i|/b_j)\).
Hence \(\rho(h_j/b_j)\to0\), so \(\|h_j\|_Z\to0\) by doubling
and norm equivalence, contradicting the inverse norm bound.
\end{proof}

To compare both examples with Proposition~\ref{prop:ultra}, we
compute the type \(2\) constants. Here \(\asymp_\delta\) means
two-sided bounds up to positive factors depending only on
\(\delta\), and \(\asymp\) denotes absolute factors.

\begin{proposition}\label{prop:sharp-type}
For \(V=Y,X,Z\) above one has \(\TT_n(V)\asymp\sqrt{L_n}\).
In particular, for \(V=X,Z\) and \(0<\delta\le1/48\),
\[
             \RR_n(V,\delta)\asymp_\delta n/\TT_n(V)^2 .
\]
Thus the order in~\eqref{eq:critical} is attained.
\end{proposition}

\begin{proof}
It suffices to consider \(Y\), since equivalent norms change the
constants by at most their distortion and
\(\TT_n(\F\oplus_2 Y)=\TT_n(Y)\).
The norm \(b\) of \(\sum_{i=1}^n\sigma_i e_i\) satisfies
\(b^2=n(1+\tfrac12\log b)\ge n(1+\tfrac14\log n)\),
so \(\TT_n(Y)\ge b/\sqrt n\).

Conversely let \(a_i=\|x_i\|_Y\), \(\sum_{i=1}^n a_i^2=1\),
\(S=\sum_i\sigma_i x_i\), \(A=\E\|S\|_Y^2>0\) and
\(z_j=(\sum_i|x_i(j)|^2)^{1/2}\).
The function \(g(t)=M(\sqrt t)\) is concave on \([0,\infty)\)
by its formula on either side of one and matching derivatives.
Apply Jensen's inequality to \(g\) coordinatewise with probability
density \(\|S\|_Y^2/A\). Since \(\E|S_j|^2=z_j^2\),
\[
 1=\E\left[\frac{\|S\|_Y^2}{A}
              \rho\left(\frac S{\|S\|_Y}\right)\right]
       \le\rho(z/\sqrt A),
\]
where the integrand is taken as zero on \(\{S=0\}\).
Since \(g(0)=0\), concavity gives subadditivity. With \(B=2\sqrt{L_n}\)
we obtain
\[
 \rho(z/B)\le\sum_i\rho(x_i/B)
 \le B^{-2}\Big(1+\tfrac12\log B+
         \tfrac12\sum_{a_i>0}a_i^2\log(1/a_i)\Big)\le1
\]
by \(\rho(x_i/a_i)=1\), \(\|x_i/a_i\|_2\le1\) for \(a_i>0\) and
the logarithmic estimate in the proof of Theorem~\ref{thm:sharp-example}.
Thus \(\sqrt A\le\|z\|_Y\le B\).
\end{proof}

The uniform upper bound gives superreflexivity of \(Z\) by
Theorem~\ref{thm:super}. By Corollary~\ref{cor:all-directions}
we may take \(\delta_0=1/48\) in
Proposition~\ref{prop:ultra}. The construction gives the same
order up to and including \(\delta=1/48\), whereas
\eqref{eq:critical} requires \(\delta<\delta_0\).

This leaves the following question. If the norm of \(X\) is
asymptotically transitive and
\[
       \liminf_{n\to\infty}\frac{\RR_n(X,\delta)}{n}=0
                         \qquad\text{for every }\delta>0,
\]
must \(X\) be a Hilbert space?

Under the finite-sum hypothesis of Corollary~\ref{cor:sumthreshold}
the answer is affirmative even without symmetry. Indeed that
corollary forces \(K_p(X)=1\), so \(K_p=1\) by testing on a line.
Then \(p=2\) by Proposition~\ref{prop:lp}, and
\(H(X)=X\) by Lemma~\ref{lem:hilbert-direction}.
In general, Theorems~\ref{thm:super} and~\ref{thm:hilbert} leave
only superreflexive spaces with \(p_X=q_X=2\) and unbounded
\(\TT_n(X)\). The examples show that~\eqref{eq:critical} alone cannot
rule out sublinear growth.

\section*{Funding}
This research did not receive any specific grant from funding agencies
in the public, commercial, or not-for-profit sectors.

\section*{Declaration of competing interest}
The author declares no competing interests.

\section*{Declaration of generative AI use}
The author used generative AI to identify relevant literature,
polish the language of the manuscript, and assist with checking
mathematical arguments. The author verified the mathematical arguments
and takes full responsibility for the results and final content of the paper.

\end{document}